\documentclass[11pt,a4paper,reqno]{amsart}
\usepackage{amsmath,amssymb,mathtools}
\usepackage[margin=25mm,top=25mm,bottom=26mm,headheight=14pt,headsep=7mm]{geometry}
\usepackage[hidelinks,bookmarksnumbered]{hyperref}
\hypersetup{pdftitle={A Kähler criterion for compact pluriclosed threefolds},
 pdfauthor={Guangzhen Ren and Kai Tang},pdfsubject={Pluriclosed metrics and Gauduchon classes on compact complex threefolds}}
\newcommand{\ddbar}{\partial\bar\partial}
\newcommand{\bpa}{\bar\partial}
\newcommand{\ka}{K\"ahler}
\newcommand{\BC}{\mathrm{BC}}
\newcommand{\R}{\mathbb R}
\newcommand{\A}{\mathrm A}
\newcommand{\arx}[1]{\href{https://arxiv.org/abs/#1}{\mbox{\textup{arXiv:#1}}}}
\newcommand{\grouphead}[2]{\par\smallskip\noindent\textit{(#1) #2.}\enspace}
\newtheorem{theorem}{Theorem}[section]
\newcommand{\ii}{\mathrm i}
\newcommand{\C}{\mathbb C}
\newtheorem{lemma}[theorem]{Lemma}
\newtheorem{proposition}[theorem]{Proposition}
\newtheorem{corollary}[theorem]{Corollary}
\theoremstyle{definition}
\newtheorem{example}[theorem]{Example}
\theoremstyle{remark}

\numberwithin{equation}{section}
\title[A K\"ahler criterion for compact pluriclosed threefolds]{A K\"ahler criterion for compact pluriclosed threefolds}
\author{Guangzhen Ren}
\author{Kai Tang}

\begin{document}
\begin{abstract}
Let $X$ be a compact complex threefold admitting a pluriclosed metric. In this paper, we prove that $X$ is \ka{} if and only if some Gauduchon class on $X$ contains a $d$-closed representative. We also show that this condition is equivalent to the equality $h^{0,1}_{\A}(X)=h^{0,1}_{\BC}(X)$ of the Aeppli and Bott--Chern numbers. In this case, the Aeppli class of every pluriclosed metric on $X$ contains a \ka{} form. As applications in dimension three, we give proofs of the Fino--Vezzoni and Streets--Tian conjectures and answer a question of Dinew--Popovici.
\end{abstract}
\maketitle

\section{Introduction}\label{sec:intro}
\subsection{Background and main results}
Let $(X^n,J)$ be a compact connected complex manifold. A Hermitian metric $g$, identified with its fundamental form, is called \emph{pluriclosed} if $\ddbar g=0$. Given such a metric $g$, when does its Aeppli class $[g]_{\A}$ contain a \ka{} form?

Buchdahl \cite[Theorem~12]{Bu} answered this question affirmatively for compact complex surfaces with even first Betti number. On a compact \ka{} manifold of any dimension, the Aeppli class of every pluriclosed metric contains a \ka{} form. This follows from the $\ddbar$-lemma and Li--Zhang \cite[Corollary~3.2]{LZ} (see Streets \cite[Lemma~2.1]{S}). Thus $[g]_{\A}$ contains a \ka{} form if and only if $X$ is \ka.

We give two cohomological criteria for a compact pluriclosed threefold to be \ka. The first is suggested by the fact that the square of a \ka{} form is a strictly positive $d$-closed $(2,2)$-form. A real Aeppli class of this bidegree is called a \emph{Gauduchon class} if it contains a strictly positive form $\Gamma$ \cite[Definition~5.1(ii)]{P}. By Michelsohn \cite{M}, such a form is the square of a Hermitian metric $\gamma$. Since $\ddbar\Gamma=0$, the metric $\gamma$ is Gauduchon.

Chiose--R\u{a}sdeaconu--\c{S}uvaina \cite[Theorem~C]{CRS} proved that a compact pluriclosed threefold is \ka{} if every Gauduchon class contains a form which is both strictly positive and $d$-closed. We show that one Gauduchon class suffices and impose no positivity condition on its closed representative. More precisely, we require only that there exist two real $(2,2)$-forms satisfying
\[
          \Gamma>0,\qquad d\Gamma_0=0,\qquad [\Gamma]_{\A}=[\Gamma_0]_{\A}.
\]

\begin{theorem}\label{th:main}
Let $g$ be a pluriclosed metric on a compact complex threefold $X$. If some Gauduchon class on $X$ contains a $d$-closed representative, then
\[
                  \kappa=g+(d\lambda)^{1,1}
\]
is a \ka{} form for some smooth real one-form $\lambda$ on $X$.
\end{theorem}

Since $(d\lambda)^{1,1}=\partial\lambda^{0,1}+\bpa\lambda^{1,0}$, the form $\kappa$ belongs to $[g]_{\A}$. The hypothesis concerns a single $(2,2)$-class and is independent of $g$. Hence the conclusion holds for \emph{every} pluriclosed metric on $X$. Conversely, a \ka{} form $\kappa$ gives $\Gamma=\Gamma_0=\kappa^2$.

Our second criterion involves only two cohomology dimensions. On a compact complex surface, the difference $h^{0,1}_{\A}-h^{0,1}_{\BC}$ of the Aeppli and Bott--Chern numbers is zero in the \ka{} case and one otherwise \cite[Remark~4.4]{CR}. On a compact pluriclosed threefold $X$, Chiose--R\u{a}sdeaconu \cite[Theorem~A]{CR} showed that this difference can only be zero or one. Theorem~\ref{th:equiv} identifies the two cases. As on surfaces, we have
\[
 h^{0,1}_{\A}(X)-h^{0,1}_{\BC}(X)
 =\begin{cases}
 0 &\text{if $X$ is \ka},\\
 1 &\text{otherwise}.
 \end{cases}
\]

To see why bidegree $(0,1)$ occurs, let $a=\lambda^{0,1}$ be the $(0,1)$-part of the one-form in Theorem~\ref{th:main}. The form $g+\partial a+\bpa\bar a$ is closed precisely when
\[
                        \ddbar a=\bpa g .
\]
Modulo $\bpa$-exact forms, the solutions of $\ddbar a=0$ form $H^{0,1}_{\A}(X)$. The space $H^{0,1}_{\BC}(X)$ consists of the $d$-closed $(0,1)$-forms. In Section~\ref{sec:elliptic} we prove that if these spaces have the same dimension, then $\ddbar a=\bpa g$ is solvable for every pluriclosed metric $g$. This gives a closed representative of $[g]_{\A}$. In Section~\ref{sec:positive} we make it positive by adding $\ii\ddbar u$ for a smooth real function $u$.

Two applications illustrate the roles of $\Gamma$ and $\Gamma_0$ in Theorem~\ref{th:main}. A Hermitian metric $\omega_B$ is \emph{balanced} if $d(\omega_B^{n-1})=0$. If the same metric is both balanced and pluriclosed, it is \ka{} \cite[Remark~1]{AI}. Fino--Vezzoni \cite[Problem~3]{FV} asked whether $X$ admits a \ka{} metric when the two metrics are allowed to differ (see also \cite{Z}). On a threefold, $\omega_B^2$ itself is strictly positive and closed, so we take $\Gamma=\Gamma_0=\omega_B^2$.

\begin{corollary}[Fino--Vezzoni]\label{co:fv}
If a compact complex threefold admits a balanced metric and a possibly different pluriclosed metric, then it is \ka.
\end{corollary}

A symplectic form $\Omega$ \emph{tames} $J$ if $\Omega(v,Jv)>0$ for every nonzero real tangent vector $v$. Streets--Tian \cite[Question~1.7]{ST} asked whether a compact complex manifold of dimension $n\ge3$ admitting such a form is \ka. For surfaces, see Li--Zhang \cite{LZ} and Streets--Tian \cite[Proposition~1.6]{ST}. The $(1,1)$-part $g$ of $\Omega$ is a Hermitian metric, called a \emph{Hermitian-symplectic} metric. Writing $\rho=\Omega^{2,0}$, we have $\partial g=-\bpa\rho$ by $d\Omega=0$, so $g$ is pluriclosed.

On a threefold, the form $\Gamma=(\Omega^2)^{2,2}=g^2+2\rho\wedge\bar\rho$ is strictly positive. The closedness of $\Omega^2$ implies $\ddbar\Gamma=0$, but $\Gamma$ need not be $d$-closed. By Lemma~\ref{lem:completion}, we can choose $\Omega$ with the prescribed $(1,1)$-part $g$ so that $[\Gamma]_{\A}$ contains a $d$-closed form $\Gamma_0$. Theorem~\ref{th:main} therefore applies.

\begin{corollary}[Streets--Tian]\label{co:st}
Let $g$ be a Hermitian-symplectic metric on a compact complex threefold $X$. Then $[g]_{\A}$ contains a \ka{} form.
\end{corollary}

Finally, if $X$ satisfies the $\ddbar$-lemma, the natural map from Bott--Chern to Aeppli cohomology is an isomorphism in every bidegree. In particular, $h^{0,1}_{\A}(X)=h^{0,1}_{\BC}(X)$. Theorem~\ref{th:equiv} therefore gives an affirmative answer to Question~1.6 of Dinew--Popovici \cite{DP} in dimension three.

\begin{corollary}\label{co:dp}
Let $X$ be a compact complex threefold satisfying the $\ddbar$-lemma. If $X$ admits a pluriclosed metric, then $X$ is \ka.
\end{corollary}

Corollary~\ref{co:fv} and Streets' theorem \cite[Theorem~1.3]{S} also imply the pluriclosed flow conjecture of Fino--Vezzoni \cite[Conjecture~1.2]{FVflow} in dimension three (see Section~\ref{sec:fvflow}).

\subsection{Related results}
\textit{(1) Balanced and Gauduchon cones.}
Let $j_p\colon H^{p,p}_{\BC}(X,\R)\to H^{p,p}_{\A}(X,\R)$ be the natural map. Its image consists of the real Aeppli classes which admit a $d$-closed representative. On a threefold, denote by $\mathcal B_X$ the cone of Bott--Chern classes of strictly positive $d$-closed $(2,2)$-forms and by $\mathcal G_X$ the cone of Gauduchon classes. The hypothesis in \cite{CRS} is $j_2(\mathcal B_X)=\mathcal G_X$. In Theorem~\ref{th:main} we require only that $\mathcal G_X\cap\operatorname{Im}j_2\ne\varnothing$. This is the weakly $2$-\ka{} condition of Alessandrini \cite[Theorem~2.2]{Al}, or equivalently the existence of a \emph{superstrong Gauduchon} metric in the terminology of Popovici--Ugarte \cite{PU}.

\grouphead{2}{\ka{} representatives of Aeppli classes}
For a proof of Streets' lemma \cite[Lemma~2.1]{S} using the numerical characterization of the \ka{} cone, see Marouani \cite[Theorem~3.1 and Remark~3.5]{Ma}. Soheil \cite[Theorem~1.4]{So} studied the behavior of \ka{} representatives under holomorphic deformations. In dimension three, Dinew--Popovici \cite{DP} showed that minimizing the torsion energy in a Hermitian-symplectic Aeppli class is equivalent to maximizing the volume, and that every critical point is \ka.

For conditions on the Chern holomorphic sectional curvature under which a pluriclosed metric on a compact \ka{} manifold is itself \ka, see Broder--Tang \cite{BT} and Tang \cite[Theorem~1.5]{T}.

\grouphead{3}{Fujiki's class $\mathcal C$ and examples in dimension three}
Chiose \cite{Ch} proved that a compact pluriclosed manifold in Fujiki's class $\mathcal C$ is \ka. This applies to Hermitian-symplectic threefolds of maximal Albanese dimension (see \cite[Proposition~4.2]{Pa}, \cite[Theorem~B]{AGL} and \cite[Corollary~4.10]{GL}). For applications to limits of holomorphically symplectic complex structures of \ka{} type, see Soldatenkov--Verbitsky \cite[Theorem~1.4]{SV}. For twistor spaces and certain holomorphic submersions, see \cite{V,Li}.

Examples of balanced threefolds admitting no pluriclosed metric include those constructed by Fu--Li--Yau via conifold transitions \cite[Corollaries~1.3 and~1.4]{FLY} and the Calabi--Gray and generalized Calabi--Gray examples in \cite[Theorem~5.3]{Fei} and \cite[Corollary~2.4]{FHP}.

\grouphead{4}{Special Hermitian metrics}
Zhao--Zheng proved the Fino--Vezzoni and Streets--Tian conjectures for compact threefolds admitting a metric with parallel Bismut torsion, treating the non-balanced and balanced cases in \cite[Corollary~1.19]{ZZn} and \cite[Corollary~5.8]{ZZ}, respectively. For related results in arbitrary dimension, see Guo--Zheng \cite{GZ} and Chen--Zheng \cite{CZb,CZ}. For pluriclosed star split pairs and locally conformally \ka{} manifolds, see Popovici \cite[Theorem~1.4]{PS} and \cite{AO,GO}, respectively.

\grouphead{5}{Lie groups and homogeneous quotients}
For nilmanifolds and solvmanifolds with invariant complex structures, see \cite{AN,EFV,FVn,FVc} and \cite{AOUV,FK,FKV,FP,FPn}, respectively. For two-step solvable Lie groups, see \cite{FS,FG,CZs}, and for Lie algebras with an abelian ideal of codimension two, see \cite{CaF,CaS}. For compact discrete quotients of homogeneous complex manifolds with compact isotropy, Kwong \cite{K} proved the Fino--Vezzoni conjecture and Cao--Chen \cite{CC} the Streets--Tian conjecture.

\grouphead{6}{Pluriclosed flow}
For convergence results with invariant initial metrics on compact quotients of Lie groups and on compact homogeneous quotients, see Fino--Vezzoni \cite[Theorem~1.3]{FVflow} and Kwong \cite[Theorem~H]{K}, respectively. On a compact \ka{} manifold $X$ with $c_1(X)=0$ in $H^2(X,\R)$, Streets \cite[Theorem~1.3]{S} proved that the flow from any pluriclosed metric converges exponentially to the unique Ricci-flat \ka{} metric in the initial Aeppli class.

\medskip
After the first version of this paper appeared, Chen--Zheng \cite{CZFV,CZST} proved the Fino--Vezzoni and Streets--Tian conjectures in arbitrary dimension. Conti--Marigliano \cite{CM} gave an independent proof of the Fino--Vezzoni conjecture. The criterion of Chen--Zheng \cite[Theorem~1]{CZST} concerns a fixed pluriclosed metric $g$. It characterizes the existence of a \ka{} metric by a uniform bound on the masses, or equivalently on the volumes, of all smooth positive forms in $[g]_{\A}$. We relate their mass criterion to our construction at the end of Section~\ref{sec:mainproof}.

\subsection{Idea of the proof}
Let $g$ be as in Theorem~\ref{th:main}. We first show that if one Gauduchon class contains a closed representative, then every real Aeppli class of type $(2,2)$ contains one. We then find a closed representative of $[g]_{\A}$ and make it positive.

\medskip
\noindent\textbf{Step 1. Closed representatives in bidegree $(2,2)$.}
\textit{(Sections~\ref{sec:inter} and~\ref{sec:obstruction})}\par\nobreak\smallskip
\noindent In terms of the map $j_2$, the first assertion reads
\[
 \mathcal G_X\cap\operatorname{Im}j_2\ne\varnothing
       \quad\Longrightarrow\quad
 \operatorname{Im}j_2=H^{2,2}_{\A}(X,\R).
\]
By the duality between Bott--Chern and Aeppli cohomology, $j_2$ is surjective precisely when $j_1$ is injective. Suppose $\ker j_1\ne0$. In Proposition~\ref{prop:current} we construct a nonzero positive $d$-closed $(1,1)$-current $T$ with $[T]_{\A}=0$. Testing $T$ against the strictly positive representative $\Gamma$ and the closed representative $\Gamma_0$ of the given Gauduchon class yields the contradiction
\[
                       0<T(\Gamma)=T(\Gamma_0)=0.
\]
Indeed, $dT=0$ allows us to replace $\Gamma$ by $\Gamma_0$, and $[T]_{\A}=0$ implies that $T$ vanishes on every $d$-closed $(2,2)$-form.

The difficulty is to obtain positivity. A nonzero class in $\ker j_1$ has a smooth closed representative $F$ with $[F]_{\A}=0$, but $F$ need not have a sign. In dimension three, $\ddbar g=0$ ensures that
\[
             Q_g(x,y)=\int_X x\wedge y\wedge g
\]
is well defined on $H^{1,1}_{\BC}(X,\R)$. Moreover, $Q_g$ is unchanged when $g$ varies in its Aeppli class. In higher dimensions the analogous pairing involves $g^{n-2}$, and $\ddbar g=0$ does not in general imply $\ddbar(g^{n-2})=0$.

Let $G_g$ be the square of the Gauduchon metric conformal to $g$ normalized by $\int_Xg\wedge G_g=1$, and set $\ell_g(x)=\int_X x\wedge G_g$. Lemma~\ref{lem:choose} gives $0\ne[F]_{\BC}\in\ker j_1$ with $Q_g(F,F)\ge0$ and $\ell_g(F)>0$. We seek $g+tF+dd^cu_t>0$ for arbitrarily large $t$. Since $F$ is closed and $[F]_{\A}=0$, Stokes' theorem gives $\int_C F=\int_D F^2=\int_X F^3=0$ for every irreducible curve $C$ and surface $D$. Thus $Q_{g+tF}(F,F)=Q_g(F,F)$ and $\int_C(g+tF)=\int_Cg>0$. By Lemmas~\ref{lem:volume} and~\ref{lem:endpoint}, a finite right endpoint can occur only if
\[
              \int_D(g+tF)^2=\int_Dg^2+2t\int_Dg\wedge F
\]
vanishes there for some $D$. By the Hodge index argument in Lemma~\ref{lem:finiteness}, only finitely many surfaces satisfy $\int_Dg\wedge F<0$. Adding $dd^cu_t$ leaves the displayed integral unchanged. Varying $g$ in its Aeppli class allows us to increase the constant term while keeping the slope fixed.

For each $L>0$ we choose a metric $k_L\in[g]_{\A}$ which agrees with $g-LF$ up to a $dd^c$-term near those surfaces. On each such surface, $\int_D(k_L+tF)^2=\int_D(g+(t-L)F)^2$ is then positive for $0\le t\le L$. At the same time we keep $\int_Xk_L\wedge G_g$ uniformly bounded. We can now find $g_L=k_L+LF+dd^cu_L>0$. After division by $L$, the only term which need not be $d$-closed is $k_L/L$. The mass bound makes it tend weakly to zero. A subsequence of $g_L/L$ then converges weakly to a closed positive current $T=F+dd^cu_\infty$, with $T(G_g)=\ell_g(F)>0$.

\medskip
\noindent\textbf{Step 2. A closed representative in bidegree $(1,1)$.}
\textit{(Section~\ref{sec:elliptic})}\par\nobreak\smallskip
\noindent By Lemma~\ref{lem:elliptic-degree-one}, the injectivity of $j_1$ gives $h^{0,1}_{\A}=h^{0,1}_{\BC}$. Wedging $\ddbar a=\bpa g$ with $g$ gives $g\wedge\ddbar a=\bpa(g^2/2)$. We replace $1/2$ by a complex-valued function $f$ and seek a $(0,1)$-form $\beta$ satisfying
\[
     g\wedge\ddbar\beta=\bpa(fg^2),\qquad
     f=c-\tfrac{\ii}{2}\bpa^*\beta,\quad c\in\C.
\]
The adjoint term makes the operator in $\beta$ elliptic of index zero. Allowing $c$ to vary raises the index to one. The space of $d$-closed $(1,0)$-forms embeds in the dual of the cokernel, so the space of solutions has dimension at least $1+h^{1,0}_{\BC}=1+h^{0,1}_{\A}$. Those with $\ddbar\beta=0$ and $f=0$ form a subspace of dimension $h^{0,1}_{\A}$. We choose a solution outside it (Lemma~\ref{lem:elliptic-existence}).

We still have to recover the part of the equation lost upon wedging with $g$. Put
\[
               W=\ddbar\beta-2f\bpa g-g\wedge\bpa f .
\]
The auxiliary equation says that $g\wedge W=0$. In dimension three, this means that $W$ is a primitive form of middle degree, so $\ii W\wedge\bar W=|W|_g^2dV_g$. Using this sign and integration by parts, we obtain
\[
             \|W\|^2+4\|\partial f\|^2+2\|\bpa f\|^2=0
\]
in $L^2(g)$ (Lemma~\ref{lem:elliptic-energy}). Hence $W=0$ and $f$ is constant. If $f=0$, then $\ddbar\beta=0$, contrary to our choice. Thus $a=\beta/(2f)$ gives a closed form $\alpha=g+\partial a+\bpa\bar a$.

\medskip
\noindent\textbf{Step 3. Positivity of the closed representative.}
\textit{(Section~\ref{sec:positive})}\par\nobreak\smallskip
\noindent Write $g=\alpha+(d\eta)^{1,1}$. The closed real two-form $\alpha+d\eta$ tames $J$. Integrating its powers gives
\[
         \int_C\alpha>0,\qquad \int_D\alpha^2>0,\qquad \int_X\alpha^3>0
\]
for every irreducible curve $C$ and surface $D$. To apply Corollary~\ref{cor:global}, we still need to prove that $\alpha$ is nef.

Along $g+t\alpha$, the curve and surface integrals increase. To apply the volume estimate of Step~1 we need $\ell_g(\alpha)>0$. The Hodge index argument excludes zero since $Q_g(\alpha,\alpha)=\int_X\alpha^3>0$. If $\ell_g(\alpha)<0$, then $\int_Dg\wedge(-\alpha)=-\int_D\alpha^2<0$ for every irreducible surface $D$. By Lemma~\ref{lem:finiteness}, there are only finitely many such surfaces. The local construction of Step~1 then gives a single $k\in[g]_{\A}$ with $\int_D k^2=\int_D\alpha^2$ on all of them. With this choice of $k$, the curve and surface integrals along $k-t\alpha$ are $(1-t)\int_C g$ and $(1-t)^2\int_D\alpha^2$, respectively. Hence neither can vanish before $t=1$. Continuing in the direction $-\alpha$ gives $g_t=k-t\alpha+dd^cu_t>0$ for $0\le t<1$ with
\[
                 0<c(k)\le\int_X g_t^3\le(1-t)^3\int_X\alpha^3 .
\]
Since $k$ is fixed, letting $t$ tend to one gives a contradiction (Lemma~\ref{lem:sign}). We can therefore find $g+t\alpha+dd^cu_t>0$ for every $t>0$. Dividing by $t$ proves nefness. For the closed nef form $\alpha$, the lower volume $\widehat v_-(\alpha)$ equals $\int_X\alpha^3>0$ (see Section~\ref{sec:prelim}). Corollary~\ref{cor:global} now gives $\alpha+dd^cu>0$.

If we assume $h^{0,1}_{\A}=h^{0,1}_{\BC}$ from the outset, we can start with Step~2. This proves \textup{(vi)}$\Rightarrow$\textup{(vii)} in Theorem~\ref{th:equiv}.

\medskip
\noindent The rest of the paper is organized as follows. In Section~\ref{sec:prelim}, we recall some preliminaries and prove a volume comparison lemma. Sections~\ref{sec:inter}--\ref{sec:positive} are devoted to the three steps above. In Section~\ref{sec:mainproof}, we prove Theorems~\ref{th:main} and~\ref{th:equiv}. Section~\ref{sec:applications} contains the applications.

\section{Preliminaries}\label{sec:prelim}
\subsection{Bott--Chern and Aeppli cohomology}
Write $A^r(X,\R)$ for the smooth real $r$-forms on $X$ and $A^{p,q}(X)$ for the smooth complex forms of type $(p,q)$, with the convention that a space with a negative index is zero. We put
\[
 d^c=\frac{\ii}{2}(\bpa-\partial),\qquad dd^c=\ii\ddbar.
\]
On a compact complex manifold of dimension $n$ the two groups used below are
\begin{align*}
 H^{p,q}_{\BC}(X)
 &=\frac{\{\alpha\in A^{p,q}(X):d\alpha=0\}}
          {\ddbar A^{p-1,q-1}(X)},\\
 H^{p,q}_{\A}(X)
 &=\frac{\{\alpha\in A^{p,q}(X):\ddbar\alpha=0\}}
          {\partial A^{p-1,q}(X)+\bpa A^{p,q-1}(X)} .
\end{align*}
Write $h^{p,q}_{\BC}$ and $h^{p,q}_{\A}$ for the respective complex dimensions, omitting $X$ when no confusion arises. In bidegree $(p,p)$, the notation $H^{p,p}_{\BC}(X,\R)$ and $H^{p,p}_{\A}(X,\R)$ refers to the subspaces fixed by conjugation. The identity on closed forms induces $j_p$ of Section~\ref{sec:intro}, since every $d$-closed form of pure type is $\ddbar$-closed and every $\ddbar$-exact form is Aeppli exact.

If $X$ satisfies the $\ddbar$-lemma, every $d$-closed form of pure type which is $\partial$-exact or $\bpa$-exact is $\ddbar$-exact. In this case the natural map from Bott--Chern to Aeppli cohomology is an isomorphism in every bidegree. For injectivity, if $\partial u+\bpa v$ is $d$-closed, then $\bpa\partial u=\partial\bpa v=0$ by type, so each summand is $\ddbar$-exact. For surjectivity, suppose $\ddbar\eta=0$. Then both $\partial\eta$ and $\bpa\eta$ are $d$-closed. Writing $\partial\eta=\ddbar u$ and $\bpa\eta=\bpa\partial v$, we see that $\eta-\bpa u-\partial v$ is a closed representative of $[\eta]_{\A}$. We do not assume the $\ddbar$-lemma in Theorem~\ref{th:main}.

For a real $d$-closed $(1,1)$-form $F$ and a real $\ddbar$-closed $(1,1)$-form $h$, we identify each real class with its set of real representatives, so that
\begin{equation}\label{eq:representatives}
\begin{aligned}
 [F]_{\BC}&=\{F+dd^c f:f\in C^\infty(X,\R)\},\\
 [h]_{\A}&=\{h+(d\eta)^{1,1}:\eta\in A^1(X,\R)\}.
\end{aligned}
\end{equation}
The second formula follows by taking real parts and writing
$(d\eta)^{1,1}=\partial\eta^{0,1}+\bpa\eta^{1,0}$. In particular, if $[F]_{\A}=0$, then $F=(d\eta)^{1,1}$. The other components of $d\eta$ need not vanish. Since $d(h+dd^cf)=dh$, a potential alone cannot make a nonclosed $h$ closed. This explains why we first change the Aeppli representative in Section~\ref{sec:elliptic} and then add a potential in Section~\ref{sec:positive}.

The pairing
\begin{equation}\label{eq:duality}
 H^{p,q}_{\BC}(X)\times H^{n-p,n-q}_{\A}(X)
 \longrightarrow\C,\qquad ([F]_{\BC},[u]_{\A})\longmapsto\int_X F\wedge u
\end{equation}
is well defined by Stokes' theorem and is nondegenerate by Bott--Chern and Aeppli Hodge theory \cite[Theorem~2.1(iii)]{P}. These spaces are finite dimensional. In particular, $j_p$ and $j_{n-p}$ are transposes under the real pairings. In dimension three this gives
\begin{equation}\label{eq:dualmap}
       \ker j_1=0 \quad\Longleftrightarrow\quad
       j_2\text{ is surjective}.
\end{equation}
Thus injectivity of $j_1$ gives closed representatives for Aeppli classes of type $(2,2)$. The case of type $(1,1)$ requires a separate argument.

In bidegree $(0,1)$ the natural map
\[
 \{\eta\in A^{0,1}(X):d\eta=0\}=H^{0,1}_{\BC}(X)
 \longrightarrow H^{0,1}_{\A}(X)
 =\frac{\ker(\ddbar\colon A^{0,1}(X)\to A^{1,2}(X))}
        {\bpa C^\infty(X,\C)}
\]
is always injective. Indeed, if $\bpa u$ is closed, then $\ddbar u=0$ and the real and imaginary parts of $u$ are constant by compactness. Thus $h^{0,1}_{\A}=h^{0,1}_{\BC}$ means precisely that every Aeppli class of type $(0,1)$ has a unique $d$-closed representative.

\subsection{Positive forms and currents}
A real $(1,1)$-form $h$ is positive definite if locally $h=\ii h_{j\bar k}\,dz^j\wedge d\bar z^k$ with $(h_{j\bar k})$ positive definite. We write $h>0$ for positivity and $h\ge0$ for semipositivity. For $n\ge2$, a strictly positive $(n-1,n-1)$-form is the $(n-1)$-st power of a unique Hermitian metric \cite{M}. In these dimensions the balanced and Gauduchon cones are
\[
 \mathcal B_X=\{[\omega_B^{n-1}]_{\BC}:\omega_B>0,\ d(\omega_B^{n-1})=0\},\qquad
 \mathcal G_X=\{[\gamma^{n-1}]_{\A}:\gamma>0,\ dd^c(\gamma^{n-1})=0\}.
\]
The cone $\mathcal G_X$ is nonempty by Gauduchon's theorem \cite{Gau}. Clearly $j_{n-1}(\mathcal B_X)\subseteq\mathcal G_X$. A class in $\mathcal G_X\cap\operatorname{Im}j_{n-1}$ has a strictly positive representative and a closed representative. They may be different.

A $(1,1)$-current $T$ acts on smooth $(n-1,n-1)$-forms. It is positive if it is nonnegative on semipositive test forms. Fix a strictly positive $(n-1,n-1)$-form $G$. Every real test form $\Phi$ satisfies $-CG\le\Phi\le CG$ for some $C$. Hence
\[
                        |T(\Phi)|\le C T(G)\qquad(T\ge0).
\]
In particular $T(G)>0$ if $T\ne0$ is positive. A sequence of positive currents $T_j$ with bounded $T_j(G)$ has a weakly convergent subsequence by weak compactness of bounded measures. If $T_j(G)\to0$, then $T_j\to0$ weakly. In Section~\ref{sec:obstruction} we use the same $G$ for both assertions.

For a real $(1,1)$-current $T$, we write $[T]_{\A}=0$ if $T=(d\eta)^{1,1}$ for a real one-form $\eta$ with distributional coefficients, as in \eqref{eq:representatives}. If $\ker j_1\ne0$ on a compact pluriclosed threefold, we shall construct a nonzero positive current of the form
\[
             T=F+dd^c u_\infty,\qquad dF=0,\qquad [F]_{\A}=0,
\]
where $F$ is smooth and $u_\infty$ is a real distribution. Then $dT=0$ and $[T]_{\A}=0$. For a $\ddbar$-closed $(2,2)$-form $\Gamma$, we have $T(\Gamma)=\int_X F\wedge\Gamma$. If $[\Gamma]_{\A}$ contains a closed form $\Gamma_0$, then $T(\Gamma)=T(\Gamma_0)=0$. The change of test form uses $dT=0$, and the vanishing uses $[T]_{\A}=0$ and $d\Gamma_0=0$.

The following example shows that $j_1$ can fail to be injective even on a compact pluriclosed threefold. In this example a smooth semipositive form gives the positive current in Proposition~\ref{prop:current}.

\begin{example}\label{ex:hopf}
Let $S=(\C^2\setminus\{0\})/\langle z\mapsto2z\rangle$ be a Hopf surface and $E$ an elliptic curve. Since a Gauduchon metric on a surface is pluriclosed, adding the pullbacks of such a metric on $S$ and a \ka{} metric on $E$ gives a pluriclosed metric on $X=S\times E$.

Under $z\mapsto2z$ the function $\log|z|^2$ changes by the constant $\log4$. Thus $d^c\log|z|^2$ descends to $S$, although the function itself does not. Denote the pullback of this one-form to $X$ by $\eta$. In covering coordinates the form
\[
 F=d\eta=dd^c\log|z|^2
\]
is semipositive of rank one, since its Hermitian matrix in the $z$ variables is $|z|^{-2}I-|z|^{-4}(\bar z_jz_k)$. As $F=d\eta$, we have $[F]_{\A}=0$. On the other hand, for any Gauduchon metric $\gamma$ on $X$,
\[
    \int_X F\wedge\gamma^2>0,\qquad
    \int_X dd^c u\wedge\gamma^2=\int_X u\,dd^c(\gamma^2)=0
\]
for every smooth function $u$ on $X$. Hence $0\ne[F]_{\BC}\in\ker j_1$. Moreover, if $[\gamma^2]_{\A}$ contained a closed form $\Gamma_0$, we would have $\int_X F\wedge\gamma^2=\int_Xd\eta\wedge\Gamma_0=0$, a contradiction. Thus no Gauduchon class on $X$ contains a $d$-closed representative.
\end{example}

For an irreducible analytic subvariety $Y$, we integrate smooth forms over $Y_{\mathrm{reg}}$, or equivalently over a resolution $\mu\colon\widetilde Y\to Y$. We use Stokes' theorem in this sense. In particular, if $\theta$ is a smooth real $dd^c$-closed $(1,1)$-form, then
\begin{equation}\label{eq:lowpowers}
 \int_C(\theta+dd^cf)=\int_C\theta,\qquad
 \int_D(\theta+dd^cf)^2=\int_D\theta^2
\end{equation}
for every irreducible curve $C$ and surface $D$. In the second identity the integral of the mixed term vanishes by $dd^c\theta=0$, and $(dd^cf)^2$ is exact. In dimension three the corresponding cubic integral can vary, since $dd^c(\theta^2)$ can be nonzero. For a general change of Aeppli representative $\theta'=\theta+(d\eta)^{1,1}$, the curve integral is still unchanged. On a surface $D$ we have $\int_D F\wedge\theta'=\int_D F\wedge\theta$ for every closed $(1,1)$-form $F$, since $\int_D F\wedge d\eta=0$. This argument does not apply to $\int_D(\theta')^2$ when $\theta$ and $\theta'$ are only $\ddbar$-closed.

\smallskip
\noindent\textit{Primitive forms in dimension three.}
We use $h=\ii\sum_{j=1}^3\zeta^j\wedge\bar\zeta^j$ in a unitary coframe and put $dV_h=h^3/3!$. For a $(p,q)$-form $\xi$ of degree $r=p+q\le3$, primitivity means $h^{4-r}\wedge\xi=0$. We use the complex orientation and extend the real Hodge star complex linearly, so that $*_h\colon A^{p,q}(X)\to A^{3-q,3-p}(X)$ and $\xi\wedge *_h\bar\xi=|\xi|_h^2dV_h$. For a primitive form we have
\[
        *_h\xi=(-1)^{r(r+1)/2}\ii^{p-q}\frac{h^{3-r}}{(3-r)!}\wedge\xi.
\]
In particular, if $\theta$ has type $(1,0)$, $\sigma$ has type $(2,0)$ and $W$ is a primitive $(1,2)$-form, then
\begin{equation}\label{eq:star}
  *_h\bar\theta=\tfrac{\ii}{2}h^2\wedge\bar\theta,\qquad
  *_h\bar\sigma=h\wedge\bar\sigma,\qquad *_h\bar W=\ii\bar W .
\end{equation}

\subsection{Volumes of potential classes}
Let $(M,b)$ be a compact connected Hermitian manifold of complex dimension $m$. For a smooth real $(1,1)$-form $\theta$ write
\[
 \mathcal P_M(\theta)=\{\theta+dd^c f:f\in C^\infty(M,\R),\ \theta+dd^cf>0\}.
\]
We call these forms the positive representatives of $\theta$ modulo $dd^c$. We say that $\theta$ is \emph{nef} if $\mathcal P_M(\theta+\varepsilon b)\ne\varnothing$ for every $\varepsilon>0$. This definition is independent of $b$ and does not require $d\theta=0$. We omit the factor $1/m!$ in volume integrals. If $\mathcal P_M(\theta)\ne\varnothing$, set
\[
 v_-(\theta)=\inf_{\omega\in\mathcal P_M(\theta)}\int_M\omega^m,\qquad
 v_+(\theta)=\sup_{\omega\in\mathcal P_M(\theta)}\int_M\omega^m .
\]
For a nef form set $\widehat v_-(\theta)=\inf_{\varepsilon>0}v_-(\theta+\varepsilon b)$. This agrees with Guedj--Lu \cite[Definitions~3.1 and~4.3]{GL}. Indeed, a lower bound $\theta+dd^cf\ge-(\varepsilon/2)b$ gives a strictly positive representative of $\theta+\varepsilon b$. Translating potentials to this positive background, we can use the smooth approximation following Definition~3.1 of \cite{GL}. Convex combinations with the positive representative then give strict positivity. For another metric $b'\le Cb$, we have $v_-(\theta+\varepsilon b')\le v_-(\theta+C\varepsilon b)$ by \cite[Proposition~3.2]{GL}, after adding the same $dd^c$-potential to make both forms positive. Taking infima and interchanging $b$ and $b'$ proves independence of $b$.

We record the precise results needed below.
\begin{itemize}
\item For a pluriclosed metric $b$ on a compact complex threefold, $0<v_-(b)\le v_+(b)<\infty$ by Angella--Guedj--Lu \cite[Theorem~B]{AGL}.
\item If $v_+(b)<\infty$ and $\theta$ is nef with $\widehat v_-(\theta)>0$, there is a quasi-plurisubharmonic function $\psi$ with analytic singularities such that $\theta+dd^c\psi\ge c b$ for some $c>0$ \cite[Definition~4.2 and Theorem~4.6]{GL}. To ensure smoothness off the pole set, one can apply Demailly's regularization in the form of \cite[Theorem~3.2]{DMP} to the \emph{closed} current $dd^c\psi\ge cb-\theta$. The smooth lower bound need not be closed. Taking the approximation error smaller than $c/2$ gives a potential smooth off an analytic set, with logarithmic poles there, and lower bound $(c/2)b$ after adding $\theta$. For $d$-closed nef $\theta$ one has $\widehat v_-(\theta)=\int_M\theta^m$ under the same upper volume bound \cite[Lemma~4.4]{GL}.
\end{itemize}
On a surface we take $b$ Gauduchon, so that $v_+(b)=\int_M b^2$ by \eqref{eq:lowpowers}. On a curve the analogous equality follows directly from Stokes' theorem.

\subsection{A volume comparison}
We shall need a lower bound for the volume of every positive representative in a potential class. The following consequence of the Hermitian Monge--Amp\`ere equation reduces this estimate to a single integral.

\begin{lemma}\label{lem:comparison}
Let $k$ and $g$ be Hermitian metrics on a compact connected complex manifold $M$ of dimension $m\ge2$. Choose $s\in C^\infty(M,\R)$ so that $G=e^s g^{m-1}$ satisfies $dd^cG=0$. If $\int_M(k-g)\wedge G\le0$, then $\int_M g^m\ge v_-(k)$.
\end{lemma}
\begin{proof}
Applying the theorem of Tosatti--Weinkove \cite[Corollary~1]{TW} to $\log(g^m/k^m)$, we obtain a smooth real function $v$ and a constant $c>0$ with
\[
             \widehat k=k+dd^cv>0,\qquad \widehat k^m=cg^m.
\]
The arithmetic-geometric mean inequality gives $\widehat k\wedge g^{m-1}\ge c^{1/m}g^m$. Multiplying by $e^s$ and integrating, we obtain
\[
 c^{1/m}\int_M g\wedge G\le\int_M\widehat k\wedge G
       =\int_M k\wedge G\le\int_M g\wedge G .
\]
Hence $c\le1$ and $\int_M g^m\ge\int_M\widehat k^m\ge v_-(k)$.
\end{proof}

\section{Intersection forms on pluriclosed threefolds}\label{sec:inter}
In Sections~\ref{sec:inter}--\ref{sec:positive} we denote the fixed pluriclosed metric on the compact complex threefold $X$ by $h$ (denoted by $g$ in Theorem~\ref{th:main}). Put $H=H^{1,1}_{\BC}(X,\R)$ and use the same letter for a closed form and its class in $H$. For $x,y\in H$ and any smooth real $dd^c$-closed $(1,1)$-form $\theta$ put
\begin{equation}\label{eq:q}
 Q_\theta(x,y)=\int_X x\wedge y\wedge\theta,\qquad
 \ell_h(x)=\int_X x\wedge G_h ,
\end{equation}
where $G_h=e^{s_h}h^2$ is determined by
\[
                 dd^cG_h=0,\qquad \int_X h\wedge G_h=1.
\]
The existence and uniqueness of $G_h$ follow from Gauduchon's theorem \cite{Gau}. Since $dd^c(y\wedge\theta)=0$ for $dy=0$ and $dd^cG_h=0$, Stokes' theorem shows that \eqref{eq:q} is well defined. Moreover, $x\wedge y$ is closed, so $Q_\theta$ depends only on $[\theta]_{\A}$. We will also use $Q_\theta$ when $\theta$ is not positive. For $\theta=h$, the analogous construction in dimension $n$ would require $dd^c(h^{n-2})=0$, which explains the role of dimension three.

\begin{lemma}\label{lem:index}
The form $Q_h$ is negative definite on $\ker\ell_h$. In particular, if $F\ne0$ in $H$ and $Q_h(F,F)\ge0$, then $\ell_h(F)\ne0$. The sign of $\ell_h(F)$ is constant along a continuous path of pluriclosed metrics on which $Q_h(F,F)$ remains nonnegative.
\end{lemma}
\begin{proof}
For $\ell_h(x)=0$, solve
\[
           \operatorname{tr}_h(dd^cf)=-\operatorname{tr}_h x.
\]
The operator on the left has the same principal symbol as a nonzero multiple of the scalar Laplacian. It has index zero, and its kernel consists of constants by the maximum principle. The identity
\[
 \int_X\operatorname{tr}_h(dd^cf)e^{s_h}h^3
 =3\int_X dd^cf\wedge G_h=0
\]
identifies the one-dimensional annihilator of the image. The compatibility condition is exactly $\ell_h(x)=0$. Thus $x'=x+dd^cf$ is primitive. If $\lambda_j$ are its eigenvalues with respect to $h$, their sum is zero and $2\sum_{i<j}\lambda_i\lambda_j=-\sum_j\lambda_j^2$. Consequently
\[
 Q_h(x,x)=-\int_X|x'|_h^2\,dV_h.
\]
Thus $Q_h(x,x)\le0$, with equality only if $x'=0$, in which case $x=0$ in $H$.

For the sign assertion, fix $h_0$ and put $a=\ell_{h_0}(F)$. The same scalar equation gives $u$ with $\operatorname{tr}_{h_0}(F+dd^cu)=3a$, since $\int_Xh_0\wedge G_{h_0}=1$. For any $h$ we have
\[
 |\ell_h(F)-a|
 \le \tfrac13\left\|\operatorname{tr}_h(F+dd^cu)-3a\right\|_{C^0}.
\]
Indeed, integrate the difference of traces against the probability measure $h\wedge G_h$ and use $dd^c G_h=0$. The right-hand side tends to zero as $h\to h_0$. Hence $\ell_h(F)$ is continuous and cannot change sign under the stated assumptions.
\end{proof}

In particular one may join any two positive representatives of the same Aeppli class by their segment. Along it $Q_h$ is fixed. We shall use Lemma~\ref{lem:index} even when $Q_h$ is degenerate on $H$.

\begin{lemma}\label{lem:finiteness}
Let $F\in H$ satisfy $\ell_h(F)>0$ and $Q_h(F,F)\ge0$. Then only finitely many irreducible surfaces $D\subset X$ satisfy
\begin{equation}\label{eq:negD}
                       p_D:=\int_D F\wedge h<0.
\end{equation}
Their Bott--Chern classes span a negative definite subspace, and there are at most $\dim_{\R}H-1$ such surfaces.
\end{lemma}
\begin{proof}
If $\ell_h(y)>0$ and $Q_h(y,y)\ge0$, set $a=\ell_h(y)/\ell_h(F)$. Lemma~\ref{lem:index} gives
\[
 0\ge Q_h(y-aF,y-aF)=Q_h(y,y)-2aQ_h(y,F)+a^2Q_h(F,F).
\]
Thus $Q_h(y,F)\ge0$.

Write $\delta_D=c_1^{\BC}(\mathcal O(D))$ with the normalization given by the integration current $[D]$. By Poincar\'e--Lelong, $[D]$ differs from a smooth curvature representative by $dd^c$ of a locally integrable function. It follows that
\[
 \ell_h(\delta_D)=\int_D G_h>0,\qquad Q_h(F,\delta_D)=p_D .
\]
For distinct irreducible surfaces $D_i,D_j$ we have
$Q_h(\delta_{D_i},\delta_{D_j})\ge0$. Indeed, first replace the representative of $\delta_{D_i}$ by its integration current. On a resolution of $D_i$ the defining section of $D_j$ pulls back to a section which is not identically zero. Applying Poincar\'e--Lelong there and using $dd^ch=0$ expresses the pairing as the integral of the pullback of $h$ over an effective divisor.

Take distinct irreducible surfaces $D_1,\ldots,D_r$ satisfying \eqref{eq:negD}. The symmetric matrix $M=(Q_h(\delta_{D_i},\delta_{D_j}))$ has nonnegative off-diagonal entries. If its largest eigenvalue were nonnegative, a maximizing unit vector for the Rayleigh quotient could be chosen with nonnegative entries $a_i$, by replacing each entry by its absolute value. For $y=\sum_i a_i\delta_{D_i}$ we would have
\[
          \ell_h(y)>0,\qquad Q_h(y,y)\ge0,\qquad Q_h(y,F)<0,
\]
contrary to the first paragraph. Thus $M$ is negative definite and the classes are independent. Their span cannot contain $F$, which proves the bound.
\end{proof}

\subsection{A direction in the kernel}
\begin{lemma}\label{lem:choose}
If $j_1$ is not injective, there is a smooth real closed $(1,1)$-form $F$ satisfying
\[
 [F]_{\BC}\ne0,\qquad [F]_{\A}=0,\qquad Q_h(F,F)\ge0,\qquad\ell_h(F)>0 .
\]
\end{lemma}
\begin{proof}
Take a nonzero class in the kernel, represented by $P+\bar P$, where $P=\partial a$ for a $(0,1)$-form $a$. Since $\partial P=0$ and $\bpa\bar P=0$, closedness of the sum gives $\bpa P=\partial\bar P=0$ by type. Put $\sigma=\bpa a$. The product rule gives
\[
 \ddbar(a\wedge\bar a)=\sigma\wedge\bar\sigma-P\wedge\bar P .
\]
Multiplying by $h$ and integrating, we get
\begin{align*}
 Q_h(\operatorname{Re}P,\operatorname{Re}P)+
 Q_h(\operatorname{Im}P,\operatorname{Im}P)
 &=\int_X P\wedge\bar P\wedge h\\
 &=\int_X\sigma\wedge\bar\sigma\wedge h\ge0.
\end{align*}
Both real forms represent classes in $\ker j_1$. At least one nonzero class has nonnegative square, since a zero class contributes zero to the sum. Choose its sign by Lemma~\ref{lem:index}.
\end{proof}

For later use, $F=(d\eta)^{1,1}$ with $dF=0$ implies
\begin{equation}\label{eq:zero}
        \int_C F=0,\qquad\int_D F^2=0,\qquad\int_X F^3=0.
\end{equation}
By type, replacing one factor $F$ by $d\eta$ leaves each integral unchanged. Stokes' theorem then gives \eqref{eq:zero}. Similarly $\int_D F\wedge k=p_D$ whenever $[k]_{\A}=[h]_{\A}$.

\section{Positive currents and cohomological obstructions}\label{sec:obstruction}
We keep the notation of Section~\ref{sec:inter}. In their variational approach, Dinew--Popovici \cite[Section~6.3]{DPvar} obtain a positive $\ddbar$-closed current as a weak limit of normalized pluriclosed metrics. Our aim is to construct a positive $d$-closed current whose Bott--Chern class is a nonzero element of $\ker j_1$.
\begin{proposition}\label{prop:current}
Suppose $X$ is a compact complex threefold with a pluriclosed metric $h$. If $\ker j_1\ne0$, there exist a form $F$ as in Lemma~\ref{lem:choose} and a real distribution $u_\infty$ such that $T=F+dd^c u_\infty$ is a nonzero positive current.
\end{proposition}
We seek positive forms $k_L+LF+dd^cu_L$ for arbitrarily large $L$, with $[k_L]_{\A}=[h]_{\A}$ and $\int_Xk_L\wedge G_h$ bounded. The surfaces in Lemma~\ref{lem:finiteness} may prevent us from taking $k_L=h$. The next two subsections explain how to prescribe $k_L$ near these surfaces while controlling its mass on $X$.

\subsection{Potentials near an analytic set}
We say that $\theta$ admits a positive representative near $Z$ if $\theta+dd^c\phi>0$ on a neighborhood of $Z$ for a smooth real function $\phi$ there. The following argument uses the gluing method of Demailly--P\u{a}un \cite[Proposition~3.3]{DMP}. For a related neighborhood criterion for $d$-closed forms on a \ka{} manifold, see Collins--Tosatti \cite[Theorem~1.1]{CT}. We give the details here for forms that are only $dd^c$-closed. For the general theory of Hermitian null loci, see Dang \cite{D}.

\begin{lemma}\label{lem:neighborhood}
Let $Z$ be a compact analytic subset of $X$ of dimension at most two, and let $\theta$ be a smooth real $(1,1)$-form near $Z$ with $dd^c\theta=0$. Suppose that for every positive-dimensional irreducible analytic $Y\subseteq Z$, one has
\[
            \int_Y\theta^{\dim Y}>0,
\]
and the pullback of $\theta$ to a resolution of $Y$ is nef. Then $\theta$ admits a positive representative near $Z$.
\end{lemma}

\begin{proof}
We argue by induction on $m=\dim Z$. At finitely many points one can use a sufficiently large multiple of the squared coordinate norm in disjoint charts. Suppose $1\le m\le2$. For each $m$-dimensional component $Y_i$ choose a resolution $\mu_i\colon M_i\to Y_i$ on which $\theta_i=\mu_i^*\theta$ is nef.

Fix a metric $b_i$ on each curve, and a Gauduchon metric $b_i$ on each surface. On a curve, a real $(1,1)$-form of positive integral can be made positive by solving the scalar Poisson equation. On a surface $M_i$, nefness gives $\int_{M_i}\theta_i\wedge b_i\ge0$ by integrating the approximate lower bounds against $b_i$ and using $dd^c b_i=0$. For every $\varepsilon>0$, \eqref{eq:lowpowers} gives
\[
 v_-(\theta_i+\varepsilon b_i)
 =\int_{M_i}(\theta_i+\varepsilon b_i)^2
 \ge\int_{M_i}\theta_i^2=\int_{Y_i}\theta^2>0 .
\]
Thus $\widehat v_-(\theta_i)>0$. As $v_+(b_i)<\infty$, Section~\ref{sec:prelim} gives a potential $\psi_i$ smooth off its analytic pole set with $\theta_i+dd^c\psi_i\ge c_i b_i$ for some $c_i>0$. On a curve use the smooth potential obtained above.

Let $A$ be the union of the lower-dimensional components of $Z$, the singular loci and pairwise intersections of the $Y_i$, the loci over which the resolutions are not isomorphisms, and the images of the pole sets. These are analytic by properness, and $\dim A<m$. On $Z\setminus A$ the $\psi_i$ descend to a smooth function $\psi$ bounded above. For a fixed ambient metric $b$, choose $C_i>0$ with $\mu_i^*b\le C_i b_i$. Then $\theta+dd^c\psi\ge c b$ in tangential directions on $Z\setminus A$, where $c=\min_i(c_i/C_i)>0$.

Suppose first that $A\ne\varnothing$. There is a smooth function $r$ off $A$ tending to $-\infty$ along $A$, with $dd^c r\ge-Cb$ there. Indeed, take the logarithm of
$\sum_j\chi_j^2\sum_\ell|f_{j\ell}|^2$ using finitely many systems of local generators of the ideal of $A$ and smooth real cutoffs supported in their charts with no common zero. Locally near $A$ use a system $f$ whose cutoff is nonzero. The other generators are holomorphic linear combinations of $f$, so the sum is $f^*Bf$ with $B$ a smooth positive definite matrix. The curvature bound for the logarithm of the squared norm of a holomorphic section gives the asserted lower bound. Compactness makes it uniform.

By induction there is a smooth ambient function $v$ near $A$ with $\theta+dd^cv>0$. On $Z\setminus A$ put $w=\psi+a r$ for $a>0$ small. It retains tangential positivity and tends to $-\infty$ along $A$. Choose a relatively compact neighborhood $U$ of $A$ in the domain of $v$ and subtract a constant from $v$ so that $w>v+1$ on $Z$ near $\partial U$. Then $w<v-1$ on $Z\setminus A$ sufficiently close to $A$. On $(U\cap Z)\setminus A$ take the regularized maximum of $v|_Z$ and $w$, using
\[
  M(x,y)=(x+y+\chi(x-y))/2 ,
\]
where $\chi$ is the convolution of $|\,\cdot\,|$ with a smooth even probability density supported in $(-1/2,1/2)$. The function $M$ is convex, its two partial derivatives are nonnegative with sum one, and it agrees with the maximum when $|x-y|\ge1/2$. The chain rule therefore preserves positivity for the same background $\theta$, regardless of $d\theta$. This gives $v|_Z$ near $A$ and $w$ outside $U$. If $A$ is empty, simply use $\psi$.

Extend the resulting function on $Z$ smoothly to a neighborhood by local extensions and a partition of unity, keeping $v$ near $A$ if $A\ne\varnothing$. The tangential Levi form is unchanged. It remains to obtain positivity in all directions on a compact subset of $Z\setminus A$. Cover it by finitely many charts disjoint from $A$ in which $Z=\{w=0\}$. Choose nonnegative cutoffs $\rho$ supported in these charts and positive on a cover of the compact subset. At points of $Z$ we have $dd^c(\rho |w|^2)=\ii\rho\sum_j dw_j\wedge d\bar w_j$ as ambient forms. These Levi forms are semipositive along $Z$ and their sum is positive in the normal directions on the compact subset. Adding a large multiple of the sum of the functions $\rho |w|^2$ gives positivity in all directions by the Schur complement and compactness, hence on a neighborhood of $Z$.

\end{proof}

\begin{corollary}\label{cor:localpath}
Let $Z\subset X$ be a compact analytic set of dimension at most two. Let $\theta_s$, $0\le s\le1$, be a smooth path of real $dd^c$-closed $(1,1)$-forms on a neighborhood of $Z$. Assume $\theta_0>0$ and $\int_Y\theta_s^{\dim Y}>0$ for all $s$ and all positive-dimensional irreducible $Y\subseteq Z$. Then $\theta_1$ admits a positive representative near $Z$.
\end{corollary}
\begin{proof}
The set of parameters admitting such a representative is open by compactness. If $s_j\to s$ and $\theta_{s_j}+dd^c\phi_j>0$ near $Z$, fix a resolution $\mu\colon M\to Y$ of any such $Y$ and a metric $b_M$ on $M$. On all of $M$,
\[
 \mu^*\theta_s+dd^c(\phi_j\circ\mu)
 \ge -C_M\|\theta_s-\theta_{s_j}\|_{C^0(Z)} b_M.
\]
Thus $\mu^*\theta_s$ is nef even if the neighborhoods shrink with $j$. Lemma~\ref{lem:neighborhood} shows that the parameter set is closed. Since it contains $0$, it contains $1$.
\end{proof}

\begin{corollary}\label{cor:global}
Let $X$ be a compact complex threefold with a pluriclosed metric $h$. Let $\theta$ be a nef real $dd^c$-closed $(1,1)$-form on $X$ with $\widehat v_-(\theta)>0$. If $\int_C\theta>0$ and $\int_D\theta^2>0$ for all irreducible curves and surfaces, then $\mathcal P_X(\theta)\ne\varnothing$.
\end{corollary}
\begin{proof}
Since $v_+(h)<\infty$, \cite[Theorem~4.6]{GL} and the regularization in Section~\ref{sec:prelim} give $\psi$ smooth off its analytic pole set $Z$ with $\theta+dd^c\psi\ge ch$ for some $c>0$. If $Z=\varnothing$, we are done. Otherwise the restrictions of $\theta$ to resolutions of subvarieties of $Z$ are nef by pullback of the defining inequalities. Lemma~\ref{lem:neighborhood} gives a smooth $\phi$ with $\theta+dd^c\phi>0$ near $Z$. After subtracting a sufficiently large constant from this local potential, take its regularized maximum with $\psi$ as in the proof of the lemma. The resulting function $u$ is smooth on $X$ and satisfies $\theta+dd^cu>0$.
\end{proof}

\subsection{Changing the metric near a divisor}
We extend a prescribed local change of $h$ near a divisor to a metric in $[h]_{\A}$. Cutting off a one-form introduces a mixed term. A $dd^c$-correction absorbs this term. Although the correction need not be supported near the divisor, its integral against $G_h$ vanishes.
\begin{lemma}\label{lem:local}
Let $Z\subset X$ be a reduced effective divisor, possibly singular. Let $h$ be a pluriclosed metric on $X$ and let $\nu$ be a smooth
real one-form on a neighborhood of $Z$ such that
$h+(d\nu)^{1,1}>0$ there. For every $\varepsilon>0$ there exists
a pluriclosed metric $k$ with
\[
 [k]_{\A}=[h]_{\A},\qquad
 k=h+(d\nu)^{1,1}\ \text{near }Z,\qquad
 \left|\int_X(k-h)\wedge G_h\right|<\varepsilon .
\]
The neighborhood on which the equality holds may depend on
$\nu$ and $\varepsilon$.
\end{lemma}

\begin{proof}
After shrinking the neighborhood, extend $\nu$ smoothly to $X$
using a cutoff. Choose a smooth Hermitian metric on $\mathcal O(Z)$
and put $r=\log|s_Z|^2$ on $X\setminus Z$, where $s_Z$ is a defining section. There $dd^cr$ is
uniformly bounded relative to $h$. This bound holds also for a singular divisor, since off $Z$ the form $dd^cr$ is a smooth curvature form up to sign.

Fix $R$ sufficiently negative that $\{r\le R\}\cup Z$ lies in the
region of prescribed positivity. Take a smooth function
$0\le\chi_0\le 1$ on $\R$, equal to one on $(-\infty,-1]$ and
zero on $[0,\infty)$. For $N>1$ set
\[
                    \chi_N(t)=\chi_0((t-R)/N).
\]
By compactness and convexity there is $a>0$ independent of $N$
such that $h+\chi_N(r)(d\nu)^{1,1}\ge 3a h$. Young's inequality
gives a constant $K$ independent of $N$ with
\[
 \chi_N'(r)(dr\wedge\nu)^{1,1}
 \ge -a h-K\chi_N'(r)^2\,\ii\partial r\wedge\bpa r .
\]
Indeed, the absolute value of the Hermitian quadratic form on the
left at $\xi\in T^{1,0}X$ is at most
$2|\chi_N'(r)|\,|\partial r(\xi)|\,|\nu^{1,0}(\xi)|$. Thus one may take $K=1+a^{-1}\|\nu^{1,0}\|_{L^\infty(h)}^2$.

Define $\Psi_N$ by $\Psi_N''=K(\chi_N')^2$ and $\Psi_N=0$ on
$(-\infty,R-N]$. Then
\[
 0\le\Psi_N'\le \frac{K}{N}\int_{\R}(\chi_0')^2\,dt .
\]
The functions $\chi_N(r)$ and $\Psi_N(r)$ extend smoothly across
$Z$, since they are constant for $r\le R-N$. Put
\[
 k_N=h+\bigl(d(\chi_N(r)\nu)\bigr)^{1,1}+dd^c\Psi_N(r).
\]
In the identity
\[
 dd^c\Psi_N(r)=\Psi_N'(r)dd^cr+P_N,\qquad
 P_N=K\chi_N'(r)^2\,\ii\partial r\wedge\bpa r\ge 0 ,
\]
the term $P_N$ absorbs the negative term involving $\partial r$
in Young's inequality. Since $dd^cr$ is bounded off $Z$, we have $\Psi_N'(r)dd^cr\ge -(C/N)h$, with $C$ independent of $N$ for fixed $\nu$. Taking $C/N\le a$ gives $k_N\ge a h$. Near $Z$ it equals
$h+(d\nu)^{1,1}$. The change from $h$ is the $(1,1)$-part of
the exterior derivative of the smooth real one-form
$\chi_N(r)\nu+d^c\Psi_N(r)$, so $k_N$ is pluriclosed in $[h]_{\A}$.

Since $dd^c G_h=0$, integration by parts gives
\[
 \int_X(k_N-h)\wedge G_h
  =\int_X\chi_N(r)\nu\wedge dG_h .
\]
For fixed $\nu$ and $R$, $\chi_N(r)\to0$ off $Z$ as $N\to\infty$. Since $Z$ has measure zero and the integrand is bounded by a fixed smooth density, the integral tends to zero by dominated convergence. In particular, $N$ can be chosen separately for each prescribed $\nu$.
\end{proof}

\subsection{The volume bound and the endpoint of a ray}
For a pluriclosed metric $k$ and a smooth real closed $(1,1)$-form $F$ set
\[
 I(k,F)=\{t\in\R:\mathcal P_X(k+tF)\ne\varnothing\},\qquad
 s(k,F)=\sup I(k,F).
\]
By openness and convexity of the cone of positive forms, $I(k,F)$ is an open interval containing zero. The following comparison will also be used in Section~\ref{sec:positive}.

\begin{lemma}\label{lem:volume}
Assume $\ell_k(F)>0$. If $t\in I(k,F)$, $t\ge0$, and
$Q_{k+rF}(F,F)\ge0$ for $0\le r\le t$, then every $g\in\mathcal P_X(k+tF)$ satisfies
\begin{equation}\label{eq:lower}
                      \int_X g^3\ge v_-(k)>0.
\end{equation}
\end{lemma}
\begin{proof}
Write $g=k+tF+dd^cf$. Along the segment $k_\lambda=(1-\lambda)k+\lambda g$, $0\le\lambda\le1$, we have $Q_{k_\lambda}(F,F)=Q_{k+\lambda tF}(F,F)\ge0$ by \eqref{eq:q} and Stokes' theorem. Thus $\ell_g(F)>0$ by Lemma~\ref{lem:index}. Since $dd^c G_g=0$,
\[
                \int_X(k-g)\wedge G_g=-t\ell_g(F)\le0.
\]
Lemma~\ref{lem:comparison} now gives $\int_X g^3\ge v_-(k)$, and $v_-(k)>0$ by \cite[Theorem~B]{AGL}. For fixed $k$, the bound is independent of $t$ and $f$.
\end{proof}

\begin{lemma}\label{lem:endpoint}
Suppose $s=s(k,F)<\infty$ and \eqref{eq:lower} holds for every $0\le t<s$ and every $g\in\mathcal P_X(k+tF)$. For $\theta=k+sF$ there is either an irreducible curve $C$ with $\int_C\theta=0$ or an irreducible surface $D$ with $\int_D\theta^2=0$.
\end{lemma}
\begin{proof}
For every $\varepsilon>0$,
\[
       \theta+\varepsilon k=(1+\varepsilon)
                         \left(k+\frac{s}{1+\varepsilon}F\right).
\]
Since $I(k,F)$ is an open interval containing zero, $s>0$ and $s/(1+\varepsilon)\in I(k,F)$. Dividing both the form and its potential by $1+\varepsilon$ identifies $\mathcal P_X(\theta+\varepsilon k)$ with $\mathcal P_X(k+\frac{s}{1+\varepsilon}F)$. Thus $\theta$ is nef and
\[
 v_-(\theta+\varepsilon k)=(1+\varepsilon)^3v_-\!\left(k+\frac{s}{1+\varepsilon}F\right)
 \ge (1+\varepsilon)^3v_-(k).
\]
Taking $b=k$ in the definition gives $\widehat v_-(\theta)>0$. By \eqref{eq:lowpowers} all the indicated intersection numbers are nonnegative limits of positive ones as $t\uparrow s$. If they were all positive, Corollary~\ref{cor:global} would give $s\in I(k,F)$, contrary to the definition of $s$ as the supremum of this open interval.
\end{proof}

\subsection{Construction of the current}
\begin{proof}[Proof of Proposition~\ref{prop:current}]
Choose $F$ by Lemma~\ref{lem:choose}, and let $\mathcal D$ be the finite set of surfaces satisfying \eqref{eq:negD}. For every positive $k$ in $[h]_{\A}$ we claim that
\begin{equation}\label{eq:endpointformula}
 s(k,F)=\min_{D\in\mathcal D}
                 \frac{\int_D k^2}{-2p_D},\qquad \min\varnothing=+\infty .
\end{equation}
Indeed, $\ell_k(F)>0$ by the segment argument of Section~\ref{sec:inter}. By \eqref{eq:zero}, $Q_{k+tF}(F,F)=Q_h(F,F)\ge0$. Moreover
\[
 \int_C(k+tF)=\int_C k,\qquad
 \int_D(k+tF)^2=\int_D k^2+2tp_D.
\]
By \eqref{eq:lowpowers}, both integrals must be positive for $t\in I(k,F)$. Thus every $D\in\mathcal D$ gives an upper bound. At a finite endpoint, Lemmas~\ref{lem:volume} and \ref{lem:endpoint} force a surface integral to vanish, since the curve integrals are constant. This proves \eqref{eq:endpointformula}.

Fix $L>0$. We construct a metric $k_L$ in $[h]_{\A}$ such that
\begin{equation}\label{eq:KL}
        \int_X k_L\wedge G_h\le2,\qquad s(k_L,F)>L.
\end{equation}
If $\mathcal D$ is empty, take $k_L=h$. Otherwise set $Z=\bigcup_{D\in\mathcal D}D$, with its reduced divisor structure. On $Z$ consider the path $h-tF$, $0\le t\le L$. On every irreducible curve the integral is unchanged, and on each component
\[
                    \int_D(h-tF)^2=\int_D h^2-2t p_D>0.
\]
These exhaust the positive-dimensional irreducible subvarieties of $Z$. By Corollary~\ref{cor:localpath}, after rescaling the parameter, there exists $\phi_L$ with $h-LF+dd^c\phi_L>0$ in a neighborhood of $Z$. Write $F=(d\eta)^{1,1}$. Apply Lemma~\ref{lem:local} to $\nu=-L\eta+d^c\phi_L$ and $\varepsilon=1$. We obtain $k_L$ satisfying the mass bound in \eqref{eq:KL} and agreeing with $h-LF+dd^c\phi_L$ near $Z$. Pulling this identity back to a resolution of each $D\in\mathcal D$ and using \eqref{eq:lowpowers} there gives
\[
        \int_D k_L^2=\int_D h^2-2L p_D \quad(D\in\mathcal D).
\]
This computation uses the prescribed local potential. The square integral need not be invariant under a general change of Aeppli representative. Formula \eqref{eq:endpointformula} now gives $s(k_L,F)=s(h,F)+L$. The lower volume bound in the endpoint argument is needed for each fixed $k_L$ separately.

For each positive integer $L$ choose $g_L=k_L+LF+dd^c u_L>0$. We have
\[
 \int_X \frac{g_L}{L}\wedge G_h
  =\ell_h(F)+\frac1L\int_X k_L\wedge G_h\longrightarrow\ell_h(F)>0.
\]
The fixed strictly positive form $G_h$ controls the masses of $k_L/L$ and $g_L/L$. By \eqref{eq:KL}, $k_L/L\to0$ weakly and, after passing to a subsequence, $g_L/L\to T\ge0$ with $T(G_h)=\ell_h(F)>0$. In particular
\[
                  dd^c(u_L/L)\longrightarrow T-F.
\]
For completeness, $dd^c$ on functions has closed image in distributions. Fix any smooth background metric and let $P=dd^c$ on functions. The scalar operator $P^*P$ is elliptic with constants as kernel. After subtracting means from $u_L/L$, apply the continuous operator $(P^*P)^{-1}P^*$ on distributions, using the Green operator on the orthogonal complement of constants. Thus $T=F+dd^cu_\infty$ for a real distribution $u_\infty$. It follows that $dT=0$ and $[T]_{\A}=0$.
\end{proof}

\section{Closed representatives of pluriclosed classes}\label{sec:elliptic}

\begin{proposition}\label{prop:elliptic}
Let $X$ be a compact complex threefold admitting a pluriclosed
metric. Suppose that the natural map
\[
 j_1\colon H^{1,1}_{\BC}(X,\R)\longrightarrow H^{1,1}_{\A}(X,\R)
\]
is injective. Then the Aeppli class of every pluriclosed metric $h$ on
$X$ contains a smooth real $d$-closed $(1,1)$-form. More precisely,
there exists a smooth $(0,1)$-form $a$ such that
\[
 \bpa h=\ddbar a,\qquad
 \alpha=h+\partial a+\bpa\bar a,\qquad d\alpha=0.
\]
\end{proposition}

Fix a pluriclosed metric $h$. All adjoints and norms in this section are taken with respect to $h$. We recall the argument of Chiose--R\u{a}sdeaconu
\cite[proof of Proposition~4.6]{CR}, since the resulting equality of
dimensions is the only cohomological input to the elliptic construction.

\begin{lemma}\label{lem:elliptic-degree-one}
If $j_1$ is injective, the natural map
$H^{0,1}_{\BC}(X)\to H^{0,1}_{\A}(X)$ is an isomorphism. In particular,
\begin{equation}\label{eq:elliptic-dimensions}
 h^{0,1}_{\A}=h^{0,1}_{\BC}=h^{1,0}_{\BC}.
\end{equation}
\end{lemma}

\begin{proof}
Injectivity in bidegree $(0,1)$ was proved in Section~\ref{sec:prelim}. We prove surjectivity.

Let $\eta\in A^{0,1}(X)$ satisfy $\ddbar\eta=0$. Then
$\partial\eta$ is $d$-closed and represents zero in Aeppli
cohomology. The complexification of $j_1$ is injective, so
$\partial\eta=\ddbar u$ for a smooth complex function $u$. Put
$\eta'=\eta-\bpa u$. We have $\partial\eta'=0$ and
$\bpa\overline{\eta'}=0$. The holomorphic one-form $\overline{\eta'}$ is closed by Jost--Yau \cite[Lemma~6 and its correction]{JY}, since $h>0$ and $\ddbar h=0$ in dimension three. We recall the argument (see also \cite[Lemma~2.7]{CR}). We have
\[
 \ddbar(\eta'\wedge\overline{\eta'})
 =\bpa\eta'\wedge\partial\overline{\eta'}.
\]
Wedge with $h$ and integrate by parts to obtain
\[
 \int_X |\bpa\eta'|_h^2\,dV_h
 =\int_X \bpa\eta'\wedge\overline{\bpa\eta'}\wedge h
 =\int_X \eta'\wedge\overline{\eta'}\wedge\ddbar h=0.
\]
The first equality follows from \eqref{eq:star} applied to $\sigma=\overline{\bpa\eta'}$. Thus $\eta'$ is $d$-closed and represents $[\eta]_{\A}$.
Complex conjugation gives the last equality in
\eqref{eq:elliptic-dimensions}.
\end{proof}

Conversely, on any compact complex manifold the equality $h^{0,1}_{\A}=h^{0,1}_{\BC}$ implies that $j_1$ is injective (see Chiose--R\u{a}sdeaconu \cite[proof of Proposition~4.6]{CR}). Indeed, let $F=\partial a+\bpa\bar a$ be a real $d$-closed $(1,1)$-form. Then $\ddbar a=0$ by type. By Section~\ref{sec:prelim}.1, we may write $a=a_0+\bpa u$ with $da_0=0$. Hence $F=\ddbar(u-\bar u)=2dd^c\operatorname{Im}u$, so $[F]_{\BC}=0$.

\subsection{An operator of index one}

Wedging $\bpa h=\ddbar a$ with $h$ gives $h\wedge\ddbar a=\bpa(\tfrac12 h^2)$. We replace $\tfrac12$ inside $\bpa$ by a function $f$ and seek a $(0,1)$-form $\beta$ in place of $a$. Lemma~\ref{lem:elliptic-energy} will recover the primitive component lost upon wedging with $h$.

\begin{lemma}\label{lem:elliptic-existence}
Assume \eqref{eq:elliptic-dimensions}. There exist
$\beta\in A^{0,1}(X)$ and $f\in C^\infty(X,\C)$ satisfying
\begin{equation}\label{eq:elliptic-kernel}
 \Xi=\ddbar\beta,\qquad h\wedge \Xi=\bpa(fh^2),\qquad (\Xi,f)\ne(0,0).
\end{equation}
\end{lemma}

\begin{proof}
Let $L_h$ denote exterior multiplication by $h$. The map
$L_h^2\colon\Lambda^{0,1}\to\Lambda^{2,3}$ is a pointwise isomorphism,
as is seen by applying it to the three elements of a unitary
$(0,1)$-coframe. To make the operator in $\beta$ elliptic, we include a term involving $\bpa^*\beta$ in $f$. For $\beta\in A^{0,1}(X)$ and $c\in\C$ set
\[
 f=c-\frac{\ii}{2}\bpa^*\beta,\qquad
 \mathcal L(\beta,c)
 =(L_h^2)^{-1}\bigl(h\wedge\ddbar\beta-\bpa(fh^2)\bigr).
\]
We consider the complex-linear map
\[
 \mathcal L\colon W^{2,2}(X,\Lambda^{0,1})\oplus\C
 \longrightarrow L^2(X,\Lambda^{0,1}),
\]
where $W^{2,2}$ is the Sobolev space of order two with square-integrable derivatives.

We compute the principal symbol in the $\beta$ variable. For a
nonzero real covector $\xi$ use the convention
$\sigma_1(\partial)(\xi)=\ii\xi^{1,0}\wedge$ and the analogous
convention for $\bpa$. By homogeneity and a unitary change of
coframe we may take $\xi^{1,0}=\zeta^1$. Let $\Pi$ be orthogonal
projection onto $\C\bar\zeta^1$. The symbol of $L_h\ddbar$ sends a
$(0,1)$-form $v$ to
\[
 -h\wedge\zeta^1\wedge\bar\zeta^1\wedge v.
\]
This vanishes for $v=\bar\zeta^1$. For $v=\bar\zeta^2$ or
$\bar\zeta^3$ it equals $(\ii/2)h^2\wedge v$, since the two surviving
orders of the factors in $h^2$ contribute equally. Thus the symbol
of $(L_h^2)^{-1}L_h\ddbar$ is $(\ii/2)(I-\Pi)$. The second-order
part contributed by $-\bpa(fh^2)$ after applying $(L_h^2)^{-1}$
is $(\ii/2)\bpa\bpa^*$. Its symbol is $(\ii/2)\Pi$, since the
symbol of $\bpa^*$ is the Hermitian adjoint of
$\ii\bar\zeta^1\wedge$. Restoring the length of $\xi$ gives
\[
 \sigma_2(\mathcal L(\,\cdot\,,0))(\xi)
 =\frac{\ii}{2}|\xi^{0,1}|_h^2 I
 =\sigma_2\!\left(\frac{\ii}{2}\Delta_{\bpa}\right)(\xi),
 \qquad
 \Delta_{\bpa}=\bpa\bpa^*+\bpa^*\bpa.
\]
In particular $\mathcal L(\,\cdot\,,0)$ is elliptic. Its difference
from $(\ii/2)\Delta_{\bpa}$ has order at most one and is compact from
$W^{2,2}$ to $L^2$ by the Rellich theorem. The self-adjoint elliptic
operator $\Delta_{\bpa}$ has index zero. The map $(\beta,c)\mapsto\mathcal L(\beta,0)$ therefore has index one, since the extra variable $c$ adds one dimension to its kernel and leaves its range unchanged. The $c$-term in $\mathcal L$ has finite rank, so $\mathcal L$ is Fredholm of complex index one. Every element of its kernel is smooth
by elliptic regularity applied to $\mathcal L(\,\cdot\,,0)$.

For each $d$-closed $(1,0)$-form $v$ the continuous complex-linear
functional
\[
 \Phi_v(Y)=\int_X v\wedge h^2\wedge Y
\]
annihilates the range of $\mathcal L$. Indeed, for smooth inputs,
\[
 \Phi_v(\mathcal L(\beta,c))
 =\int_X v\wedge h\wedge\ddbar\beta
   -\int_X v\wedge\bpa(fh^2)=0.
\]
The first integral vanishes because
$\ddbar(v\wedge h)=v\wedge\ddbar h=0$, and the second because
$\bpa v=0$. Density gives the conclusion for Sobolev inputs.
The assignment $v\mapsto\Phi_v$ is injective since
$\Phi_v(\bar v)=-2\ii\|v\|_{L^2(h)}^2$.
Since $H^{1,0}_{\BC}(X)$ consists of the closed $(1,0)$-forms, the
index formula gives
\[
 \dim_{\C}\ker\mathcal L
 =1+\dim_{\C}\operatorname{coker}\mathcal L
 \ge 1+h^{1,0}_{\BC}.
\]

It remains to count those kernel elements for which both
$\ddbar\beta$ and $f$ vanish. Integration of $f$ against $dV_h$
gives $c=0$, since $\bpa^*\beta$ is orthogonal to constants.
The remaining conditions are
\[
 \ddbar\beta=0,\qquad \bpa^*\beta=0.
\]
Every Aeppli class of type $(0,1)$ has a unique representative with
these properties. In fact, starting from $\eta$ with $\ddbar\eta=0$,
solve $\bpa^*\bpa u=\bpa^*\eta$ on functions and set
$\beta=\eta-\bpa u$. Solvability follows from self-adjoint ellipticity
and the fact that the kernel on functions consists of constants.
Uniqueness follows since a $\bpa$-exact form orthogonal to the image
of $\bpa$ is zero. Thus the subspace with $(\Xi,f)=(0,0)$ has dimension $h^{0,1}_{\A}$. By \eqref{eq:elliptic-dimensions} we obtain
\[
 \dim_{\C}\ker\mathcal L\ge 1+h^{1,0}_{\BC}
       =1+h^{0,1}_{\A}>h^{0,1}_{\A},
\]
which proves \eqref{eq:elliptic-kernel}.
\end{proof}

\subsection{The primitive component}

\begin{lemma}\label{lem:elliptic-energy}
Suppose $\beta$ and $f$ satisfy \eqref{eq:elliptic-kernel}. Then $f$
is a nonzero constant and $\Xi=2f\bpa h$.
\end{lemma}

\begin{proof}
Put
\[
 U=\Xi-2f\bpa h,\qquad W=U-h\wedge\bpa f.
\]
The equation $h\wedge \Xi=h^2\wedge\bpa f+2fh\wedge\bpa h$ gives $h\wedge W=0$. In complex
dimension three this is precisely the primitivity condition for the
$(1,2)$-form $W$. We will prove
\begin{equation}\label{eq:elliptic-energy}
 \int_X \ii W\wedge\bar W
 =-\int_X \ii h^2\wedge
 \bigl(2\partial f\wedge\bpa\bar f+\partial\bar f\wedge\bpa f\bigr).
\end{equation}

For a smooth complex function $q$ put $S_q=\ddbar(qh^2)$. Since
$\Xi=d(\bpa\beta)$, we have $d\Xi=0$ and
$\int_X \Xi\wedge\bar \Xi=0$ by Stokes' theorem. Applying $\partial$ to
the middle equation in \eqref{eq:elliptic-kernel} and then taking
complex conjugates gives
\[
 \partial h\wedge \Xi=S_f,\qquad
 \bpa h\wedge\bar \Xi=-S_{\bar f}.
\]
Here $\overline{S_f}=-S_{\bar f}$ since
$\bpa\partial=-\partial\bpa$. Interchanging two three-forms
introduces a minus sign. Expanding $U\wedge\bar U$ therefore gives
\begin{align*}
 \int_X U\wedge\bar U
 &=-2\int_X\bigl(\bar f \Xi\wedge\partial h
                   +f\bpa h\wedge\bar \Xi\bigr)
    +4\int_X|f|^2\bpa h\wedge\partial h\\
 &=2\int_X\bigl(\bar f S_f+f S_{\bar f}\bigr)
    -4\int_X|f|^2\partial h\wedge\bpa h .
\end{align*}
Integrating by parts twice, we obtain
\begin{align*}
 \int_X(\bar f S_f+f S_{\bar f})
 &=\int_X h^2\wedge(f\ddbar\bar f+\bar f\ddbar f)\\
 &=\int_X |f|^2\ddbar(h^2)
   -\int_X h^2\wedge
    \bigl(\partial f\wedge\bpa\bar f+\partial\bar f\wedge\bpa f\bigr).
\end{align*}
Since $\ddbar h=0$, the product rule gives
$\ddbar(h^2)=2\partial h\wedge\bpa h$. The terms involving $|f|^2$
cancel, leaving
\[
 \int_X U\wedge\bar U
 =-2\int_X h^2\wedge
   \bigl(\partial f\wedge\bpa\bar f+\partial\bar f\wedge\bpa f\bigr).
\]
Finally $h\wedge W=h\wedge\bar W=0$, so both cross terms in the
expansion of $U\wedge\bar U$ vanish and
\[
 U\wedge\bar U=W\wedge\bar W-h^2\wedge\partial\bar f\wedge\bpa f .
\]
This proves \eqref{eq:elliptic-energy}.

By primitivity of $W$ and \eqref{eq:star} we have
\[
 \ii W\wedge\bar W=|W|_h^2\,dV_h,\qquad
 \ii h^2\wedge\theta\wedge\bar\theta=2|\theta|_h^2\,dV_h
\]
for any $(1,0)$-form $\theta$.
Since $|\partial\bar f|_h=|\bpa f|_h$, \eqref{eq:elliptic-energy} reads
\begin{equation}\label{eq:energy-norm}
 \|W\|_{L^2(h)}^2+
 4\|\partial f\|_{L^2(h)}^2+2\|\bpa f\|_{L^2(h)}^2=0.
\end{equation}
Hence $W=0$ and $f$ is constant. The
definition of $W$ now yields $\Xi=2f\bpa h$. The last condition in
\eqref{eq:elliptic-kernel} excludes $f=0$.
\end{proof}

\begin{proof}[Proof of Proposition~\ref{prop:elliptic}]
Apply Lemmas~\ref{lem:elliptic-degree-one},
\ref{lem:elliptic-existence} and \ref{lem:elliptic-energy} and put
$a=\beta/(2f)$. Then $\ddbar a=\bpa h$. The real form
$\alpha=h+\partial a+\bpa\bar a$ satisfies
\[
 \bpa\alpha=\bpa h-\ddbar a=0,\qquad
 \alpha-h=\bigl(d(a+\bar a)\bigr)^{1,1}.
\]
Reality implies $\partial\alpha=0$, and the second identity shows that
$[\alpha]_{\A}=[h]_{\A}$.
\end{proof}

Under the hypotheses of Proposition~\ref{prop:elliptic}, $j_1$ is also surjective. Indeed, for any smooth
real $\ddbar$-closed $(1,1)$-form $\eta$, both $h$ and
$h+t\eta$ are pluriclosed metrics for all sufficiently small $t>0$.
Subtract their closed representatives and divide by $t$ to obtain a
closed representative of $[\eta]_{\A}$. Positivity of a closed
representative of $[h]_{\A}$ requires a separate argument.

\section{Positivity of closed representatives}\label{sec:positive}
Let $h$ be a pluriclosed metric on a compact complex threefold $X$, and let $\alpha$ be a smooth real $d$-closed $(1,1)$-form with $[\alpha]_{\A}=[h]_{\A}$. We make no assumption on $j_1$ in this section.

\begin{proposition}\label{prop:positive}
Under these assumptions, there is a smooth real function $u$ such that $\alpha+dd^cu>0$.
\end{proposition}

\subsection{Numerical identities}
Write $h=\alpha+(d\eta)^{1,1}$ for a real one-form $\eta$, and put
\[
       \Omega=\alpha+d\eta=h+\tau+\bar\tau,\qquad
       \tau=(d\eta)^{2,0}.
\]
Then $\Omega$ tames $J$ and $[\Omega]_{\mathrm{dR}}=[\alpha]_{\mathrm{dR}}$. For the quadratic and cubic identities below, see Chiose \cite[Lemma~2.1]{Ch} and Chiose--R\u{a}sdeaconu--\c{S}uvaina \cite[Section~4]{CRS}. For every irreducible curve $C$ and surface $D$ we have
\begin{equation}\label{eq:numbers}
\begin{aligned}
 V:=\int_X\alpha^3
 &=\int_X\alpha^2\wedge h
   =\int_X h^3+6\int_X h\wedge\tau\wedge\bar\tau>0,\\
 A_D:=\int_D\alpha^2
 &=\int_D\alpha\wedge h
   =\int_D h^2+2\int_D\tau\wedge\bar\tau>0,\\
 \int_C\alpha&=\int_C h>0.
\end{aligned}
\end{equation}
The first equalities follow by pairing $\alpha^2$, $\alpha$ and $1$ with $h-\alpha$ on $X$, $D$ and $C$, respectively. For the remaining ones, integrate the powers of $\Omega$ and use $[\Omega]_{\mathrm{dR}}=[\alpha]_{\mathrm{dR}}$. Only terms with equal numbers of $\tau$ and $\bar\tau$ contribute by type. The mixed terms are nonnegative, as follows in a unitary coframe. On a singular subvariety the same computation applies after pullback to a resolution. Strict positivity follows from the regular locus.

In particular $Q_h(\alpha,\alpha)=V>0$, so $\ell_h(\alpha)\ne0$ by Lemma~\ref{lem:index}. To apply Lemma~\ref{lem:volume} with $F=\alpha$, we need to show that $\ell_h(\alpha)>0$.

\subsection{The sign of the Gauduchon pairing}
\begin{lemma}\label{lem:sign}
We have $\ell_h(\alpha)>0$.
\end{lemma}
\begin{proof}
Suppose that $\ell_h(\alpha)<0$. Apply Lemma~\ref{lem:finiteness} to $F=-\alpha$. For every irreducible surface $D$ we have
\[
                 \int_D F\wedge h=-A_D<0 .
\]
Consequently there are only finitely many irreducible surfaces on $X$. Denote their union by $Z$.

We choose a single metric $k\in[h]_{\A}$ such that $\int_D k^2=A_D$ for every $D$. If $Z=\varnothing$, take $k=h$. Otherwise, consider $\theta_s=(1-s)h+s\alpha$, $0\le s\le1$. By \eqref{eq:numbers},
\[
 \int_C\theta_s=\int_C h,\qquad
 \int_D\theta_s^2=(1-s)^2\int_Dh^2+(2s-s^2)A_D>0.
\]
Corollary~\ref{cor:localpath} gives $\alpha+dd^c\phi>0$ near $Z$. Applying Lemma~\ref{lem:local} with $\nu=-\eta+d^c\phi$, we obtain $k\in[h]_{\A}$ equal to $\alpha+dd^c\phi$ near $Z$. Applying \eqref{eq:lowpowers} on a resolution of each $D$, we obtain
\begin{equation}\label{eq:equal-area}
                    \int_D k^2=A_D
\end{equation}
for every irreducible surface $D$. This equality uses the prescribed local potential. The mixed identity $\int_D k\wedge\alpha=A_D$ follows from $d\alpha=0$ and $[k]_{\A}=[\alpha]_{\A}$ alone. We now keep $k$ fixed.

For $t\in I(k,-\alpha)\cap[0,1)$, let $g_t=k-t\alpha+dd^c u_t$ be any positive representative modulo $dd^c$. By Lemma~\ref{lem:index} along the segment from $h$ to $k$, we have $\ell_k(-\alpha)>0$. Since $[k]_{\A}=[h]_{\A}$, for every $0\le r\le t$ we have
\[
 Q_{k-r\alpha}(-\alpha,-\alpha)=(1-r)V>0.
\]
It follows from Lemma~\ref{lem:volume} that $\int_Xg_t^3\ge v_-(k)>0$. On the other hand, \eqref{eq:numbers} and \eqref{eq:equal-area} give
\[
 \int_C(k-t\alpha)=(1-t)\int_C h,\qquad
 \int_D(k-t\alpha)^2=(1-t)^2 A_D.
\]
If $s(k,-\alpha)<1$, both quantities would be strictly positive at the endpoint, contradicting Lemma~\ref{lem:endpoint}. Hence $[0,1)\subset I(k,-\alpha)$.

Write $k=\alpha+(d\xi)^{1,1}$ with $\xi$ a real one-form. The closed form $(1-t)\alpha+d\xi+dd^cu_t$ has $(1,1)$-part $g_t$. Its $(2,0)$-part is $(d\xi)^{2,0}$, so the same expansion as in \eqref{eq:numbers} gives
\[
 0<v_-(k)\le\int_Xg_t^3
 \le\int_X\bigl((1-t)\alpha+d\xi+dd^cu_t\bigr)^3=(1-t)^3V .
\]
Since $k$ is fixed, taking $t=1-1/j$ gives $0<v_-(k)\le V/j^3$ for all $j\ge1$, a contradiction.
\end{proof}

\subsection{Nefness and strict positivity}
\begin{proof}[Proof of Proposition~\ref{prop:positive}]
Consider the ray $h+t\alpha$. Lemma~\ref{lem:sign} gives the required sign at $t=0$. For $t\ge0$, \eqref{eq:numbers} implies
\begin{align*}
 Q_{h+t\alpha}(\alpha,\alpha)&=(1+t)V,\\
 \int_C(h+t\alpha)&=(1+t)\int_C h,\\
 \int_D(h+t\alpha)^2&=\int_D h^2+(2t+t^2)A_D .
\end{align*}
All three quantities remain positive. By Lemmas~\ref{lem:volume} and \ref{lem:endpoint}, $s(h,\alpha)=+\infty$. Given $t>0$, take $u_t$ with $h+t\alpha+dd^cu_t>0$. Division by $t$ gives
\[
                    \alpha+dd^c(u_t/t)>-h/t,
\]
so $\alpha$ is nef. We have $v_+(h)<\infty$ by Angella--Guedj--Lu \cite[Theorem~B]{AGL}. Since $\alpha$ is closed, Guedj--Lu \cite[Lemma~4.4]{GL} now give $\widehat v_-(\alpha)=\int_X\alpha^3=V>0$. Together with the curve and surface inequalities in \eqref{eq:numbers}, this verifies the hypotheses of Corollary~\ref{cor:global}. We obtain $\alpha+dd^cu>0$ for some smooth real $u$, and this form is closed.
\end{proof}

\section{Proof of the main theorem and equivalent criteria}\label{sec:mainproof}
\begin{proof}[Proof of Theorem~\ref{th:main}]
Let $\Gamma>0$ be a smooth $(2,2)$-form whose Aeppli class contains a closed real form $\Gamma_0$. If $j_1$ is not injective, Proposition~\ref{prop:current} gives a nonzero positive current $T=F+dd^cu_\infty$ with $[F]_{\A}=0$ and $dF=0$. Then
\[
 0<T(\Gamma)=\int_X F\wedge\Gamma
            =\int_X F\wedge\Gamma_0=0.
\]
The first equality follows from $\ddbar\Gamma=0$. Since $dF=0$, we may replace $\Gamma$ by $\Gamma_0$ in the second. The last equality follows from $[F]_{\A}=0$ and $d\Gamma_0=0$. This proves the injectivity of $j_1$.

For the given pluriclosed metric $g$, Proposition~\ref{prop:elliptic} gives a smooth real closed form $\alpha=g+(d\lambda_0)^{1,1}$ for some real one-form $\lambda_0$. By Proposition~\ref{prop:positive}, $\kappa=\alpha+dd^cu>0$ for some smooth real $u$. Then $d\kappa=0$ and $\lambda=\lambda_0+d^cu$ has the required property.
\end{proof}

In the above proof, the existence of a closed representative in one Gauduchon class implies that $j_1$ is injective. By \eqref{eq:dualmap}, every Aeppli class of bidegree $(2,2)$ then contains a closed representative. On the other hand, the only consequence of the injectivity of $j_1$ used in the elliptic argument of Section~\ref{sec:elliptic} is the equality $h^{0,1}_{\A}=h^{0,1}_{\BC}$. We thus obtain the following characterization.

\begin{theorem}\label{th:equiv}
Let $X$ be a compact complex threefold admitting a pluriclosed metric. The following conditions are equivalent.
\begin{enumerate}
\item[\textup{(i)}] $X$ is \ka.
\item[\textup{(ii)}] $X$ admits a balanced metric.
\item[\textup{(iii)}] $\mathcal G_X\cap\operatorname{Im}j_2\ne\varnothing$.
\item[\textup{(iv)}] There is no nonzero positive $d$-closed $(1,1)$-current with zero Aeppli class.
\item[\textup{(v)}] $j_1$ is injective, or equivalently $j_2$ is surjective.
\item[\textup{(vi)}] $h^{0,1}_{\A}=h^{0,1}_{\BC}$.
\item[\textup{(vii)}] The Aeppli class of every pluriclosed metric contains a \ka{} form.
\end{enumerate}
\end{theorem}
\begin{proof}
A \ka{} metric is balanced, and the square of a balanced metric is closed. Thus (i)$\Rightarrow$(ii)$\Rightarrow$(iii). For (iii)$\Rightarrow$(iv), choose $\Gamma>0$ and $\Gamma_0$ in the same Gauduchon class with $d\Gamma_0=0$. Any nonzero positive current $T$ with $dT=0$ and $[T]_{\A}=0$ would give $0<T(\Gamma)=T(\Gamma_0)=0$. By Alessandrini \cite[Theorem~2.2]{Al}, (iii) and (iv) are equivalent even without a pluriclosed metric.

If $j_1$ is not injective, Proposition~\ref{prop:current} gives a nonzero positive $d$-closed $(1,1)$-current whose Aeppli class vanishes. This proves (iv)$\Rightarrow$(v), where the dual formulation follows from \eqref{eq:dualmap}. Lemma~\ref{lem:elliptic-degree-one} and the observation following its proof give (v)$\Leftrightarrow$(vi).

Assume (vi) and fix any pluriclosed metric $h$. By conjugation, \eqref{eq:elliptic-dimensions} holds. Lemmas~\ref{lem:elliptic-existence} and \ref{lem:elliptic-energy} give $\ddbar\beta=2f\bpa h$ with $f$ a nonzero constant. Taking $a=\beta/(2f)$ gives a closed representative $h+\partial a+\bpa\bar a$ of $[h]_{\A}$. Proposition~\ref{prop:positive} now gives (vii). Since $X$ admits a pluriclosed metric, (vii) implies (i).
\end{proof}

Since in dimension three the pluriclosed and astheno-\ka{} conditions coincide, Chiose--R\u{a}sdeaconu \cite[Theorem~A]{CR} give
\[
          h^{0,1}_{\BC}(X)\le h^{0,1}_{\A}(X)\le h^{0,1}_{\BC}(X)+1 .
\]
The equivalence of \textup{(i)} and \textup{(vi)} in Theorem~\ref{th:equiv} characterizes equality on the left. Hence equality on the right holds precisely when $X$ is non-\ka.

For comparison with the mass criterion of Chen--Zheng \cite[Theorem~1]{CZST}, suppose that $X$ is non-\ka{} and fix any pluriclosed metric $h$. By Theorem~\ref{th:equiv}, $\ker j_1\ne0$. The proof of Proposition~\ref{prop:current} gives $g_L=k_L+LF+dd^cu_L>0$. Since $[F]_{\A}=0$ and $[k_L]_{\A}=[h]_{\A}$, all these forms belong to the same Aeppli class $[h]_{\A}$. As $dd^cG_h=0$,
\[
                 \int_X g_L\wedge G_h=L\ell_h(F)+O(1),\qquad \ell_h(F)>0 .
\]
The error term is $\int_X k_L\wedge G_h$, bounded by \eqref{eq:KL}. Thus the masses grow linearly in $L$, since for $G_h=\gamma_h^2$ we have $\int_X(\operatorname{tr}_{\gamma_h}g_L)\gamma_h^3=3\int_X g_L\wedge G_h$. Moreover, $k_L/L\to0$ weakly, and along a subsequence $g_L/L$ converges weakly to a positive $d$-closed current $T=F+dd^cu_\infty$ with $[T]_{\A}=0$ and $T(G_h)=\ell_h(F)>0$.

\section{Applications}\label{sec:applications}
\subsection{Balanced and pluriclosed metrics}\label{sec:fvflow}
\begin{proof}[Proof of Corollary~\ref{co:fv}]
Let $\omega_B$ be balanced and $g$ pluriclosed. Take $\Gamma=\Gamma_0=\omega_B^2$ in Theorem~\ref{th:main}. This gives a \ka{} form in $[g]_{\A}$. No relation between the two given metrics is needed.
\end{proof}

Let $X$ be a compact balanced threefold with $c_1(X)=0$ in $H^2(X,\R)$ and fix a pluriclosed metric $\omega_0$. Corollary~\ref{co:fv} shows that $X$ is \ka. By Streets \cite[Theorem~1.3]{S}, the pluriclosed flow from $\omega_0$ exists for all time and converges exponentially to the unique Ricci-flat \ka{} metric in $[\omega_0]_{\A}$. This proves Conjecture~1.2 of Fino--Vezzoni \cite{FVflow} in dimension three.

\subsection{Hermitian-symplectic metrics}
Yau--Zhao--Zheng \cite[Lemma~1]{YZZ} showed that a compact Hermitian-symplectic manifold admits a strongly Gauduchon metric $\gamma$, i.e., $\partial\gamma^{n-1}$ is $\bpa$-exact. See also Dinew--Popovici \cite[Proposition~2.1]{DP}. In dimension three we show that $\gamma$ can be chosen so that $\partial\gamma^2=\ddbar u$ for some $(2,1)$-form $u$. Then $\gamma^2-\bpa u-\partial\bar u$ is a closed representative of $[\gamma^2]_{\A}$, as required by Theorem~\ref{th:main}.

Dinew--Popovici \cite[Section~7.1]{DP} associate a strictly positive $(2,2)$-form to a Hermitian-symplectic metric $g$ on a compact complex threefold. Under the page-$1$-$\ddbar$ hypothesis, they prove that the $E_2$-Aeppli class of this form has a unique $E_2$-Bott--Chern lift \cite[Corollary~7.8]{DP}. We show directly that its ordinary Aeppli class contains a $d$-closed representative without this hypothesis. We fix $g$ and vary its \emph{completion}, a real closed two-form with $(1,1)$-part $g$.

\begin{lemma}\label{lem:completion}
Let $g$ be a Hermitian-symplectic metric on a compact complex threefold. There is a real closed two-form $\Omega$ with $\Omega^{1,1}=g$ for which
\[
       \Gamma=(\Omega^2)^{2,2}>0,\qquad
       [\Gamma]_{\A}\in\operatorname{Im}j_2 .
\]
\end{lemma}
\begin{proof}
Write a completion as $\Omega=g+\rho+\bar\rho$ with $\rho$ of type $(2,0)$. The possible choices of $\rho$ form an affine space modeled on the finite-dimensional space of $d$-closed $(2,0)$-forms. Choose $\rho$ of minimal $L^2(g)$-norm, as in Dinew--Popovici \cite[Lemma and Definition~3.1, Observation~3.2]{DP}. For every $d$-closed $(2,0)$-form $\sigma$, the variation $\rho+t\sigma$, $t\in\C$, gives
\begin{equation}\label{eq:orth}
             0=\langle\rho,\sigma\rangle_{L^2(g)}
               =\int_X g\wedge\rho\wedge\bar\sigma .
\end{equation}
Here we used $*_g\bar\sigma=g\wedge\bar\sigma$ from \eqref{eq:star}.

Set $B=(\Omega^2)^{3,1}=2g\wedge\rho$. By type, $\ddbar B=0$. Every Bott--Chern class of bidegree $(0,2)$ is represented by a form $\bar\sigma$ as in \eqref{eq:orth}. Thus \eqref{eq:orth} gives $\int_X B\wedge\bar\sigma=0$ for all such $\sigma$, and \eqref{eq:duality} yields $[B]_{\A}=0$. There are forms $u$ and $v$ of types $(2,1)$ and $(3,0)$ with $B=\partial u+\bpa v$. Since
\[
              \Omega^2=B+\Gamma+\bar B,\qquad
              \Gamma=g^2+2\rho\wedge\bar\rho>0,
\]
we obtain the real closed form
\[
 \Gamma_0=\Omega^2-d(u+v+\bar u+\bar v)
          =\Gamma-\bpa u-\partial\bar u.
\]
Thus $\ddbar\Gamma=0$ and $[\Gamma_0]_{\A}=[\Gamma]_{\A}$. Writing $\Gamma=\gamma^2$ by Michelsohn's root theorem \cite{M}, we obtain $\partial(\gamma^2)=\ddbar u$. In particular, $\gamma$ is Gauduchon.
\end{proof}

\begin{proof}[Proof of Corollary~\ref{co:st}]
As observed in Section~\ref{sec:intro}, $g$ is pluriclosed. Lemma~\ref{lem:completion} supplies the Gauduchon class in Theorem~\ref{th:main}. Hence $[g]_{\A}$ contains a \ka{} form.
\end{proof}

For the minimal completion $\Omega$ and any \ka{} form $\kappa\in[g]_{\A}$, Dinew--Popovici \cite[Proposition~7.11(b)]{DP} give $[\Omega]_{\mathrm{dR}}=[\kappa]_{\mathrm{dR}}$, since $\kappa$ is its own minimal completion. This may fail for other completions. On a complex three-torus, take a flat \ka{} metric $\kappa$ and a nonzero constant $(2,0)$-form $\sigma$. Then $\kappa+\sigma+\bar\sigma$ completes $\kappa$ but its de Rham class has a nonzero $(2,0)$-component.

\subsection{The question of Dinew--Popovici}
\begin{proof}[Proof of Corollary~\ref{co:dp}]
Since $X$ satisfies the $\ddbar$-lemma, the natural map $H^{0,1}_{\BC}(X)\to H^{0,1}_{\A}(X)$ is an isomorphism. The conclusion follows from \textup{(vi)}$\Rightarrow$\textup{(i)} in Theorem~\ref{th:equiv}. Alternatively, every pluriclosed metric on such a manifold is Hermitian-symplectic \cite[Lemma~3.1]{P}, so Corollary~\ref{co:st} also applies.
\end{proof}

\section*{Acknowledgements}
We are grateful to Professor Hisashi Kasuya for his interest in our work and for his helpful comments. The second author is deeply grateful to Professor Fangyang Zheng for introducing him to non-\ka{} geometry and for his guidance, encouragement and support over the years.

\section*{AI use declaration}
The authors began by reading the paper of Chiose--R\u{a}sdeaconu--\c{S}uvaina~\cite{CRS} on balanced manifolds and SKT metrics. Over the past year, they have studied the literature on the Fino--Vezzoni and Streets--Tian conjectures and discussed related questions.

In their subsequent exchanges with ChatGPT (OpenAI), the authors focused on characterizing the existence of a \ka{} metric on a compact pluriclosed threefold in terms of Bott--Chern and Aeppli cohomology. These exchanges helped them refine the formulation of the problem and clarify its geometric motivation. They also used ChatGPT to explore constructions, work through several steps in the proofs, check calculations and assist in drafting and revising the manuscript. The authors take full responsibility for the contents of this paper.

\renewcommand{\bibliofont}{\small}

\par\vspace{.7\baselineskip}
\noindent\begin{minipage}[t]{\linewidth}
\normalfont\normalsize\raggedright
Guangzhen Ren\\
Department of Mathematics\\
Zhejiang International Studies University\\
Hangzhou 310023\\
China\\
e-mail: \href{mailto:gzren@zisu.edu.cn}{\texttt{gzren@zisu.edu.cn}}

\vspace{\baselineskip}
Kai Tang\\
School of Mathematical Sciences\\
Zhejiang Normal University\\
Jinhua, Zhejiang 321004\\
China\\
e-mail: \href{mailto:kaitang001@zjnu.edu.cn}{\texttt{kaitang001@zjnu.edu.cn}}
\end{minipage}

\end{document}